\documentclass[12pt]{amsart}
\usepackage{epsfig,color,wrapfig}
\usepackage{graphicx}
\usepackage{float}
\usepackage{subcaption}
\usepackage{extarrows}

\makeatother

\theoremstyle{definition}

\newtheorem*{thm*}{Theorem}
\newtheorem{thm}{Theorem}[section]
\newtheorem{cor}[thm]{Corollary}
\newtheorem{que}[thm]{Question}
\newtheorem{lem}[thm]{Lemma}

\newtheorem{defn}[thm]{Definition}

\newtheorem{rmk}[thm]{Remark}

\numberwithin{equation}{section}

\title{Asymptotic Geometry and Rigidity of Periodic Translating Solitons}

\author{Jui-En Chang}
\address{Department of Mathematics, National Chung Cheng University, No. 168, Sec. 1, Daxue Rd., Minxiong Township, Chiayi County, 621301, Taiwan}
\email{jechang@ccu.edu.tw}
\thanks{The first author is supported by NSTC-114-2115-M-194-005.}

\author{Yuan Shyong Ooi}
\address{Department of Applied Mathematics, National University of Tainan, No. 33, Sec. 2, Shu-Lin St., West Central District, Tainan City 700301, Taiwan}
\email{yuanshyong@mail.nutn.edu.tw}
\thanks{The second author is supported by NSTC-115-2115-M-024-002-MY2}

\date{\today}

\subjclass[2020]{Primary 53E10; Secondary 53A10, 53C21, 35B40, 35J60}
\keywords{Mean curvature flow, Translating solitons, Periodic, Helicoidal surface, Rigidity}

\usepackage{latexsym, amsmath,amssymb}
\usepackage{amsmath}
\usepackage{amsfonts}
\usepackage{amssymb}
\usepackage{amscd}
\usepackage{amsthm}
\usepackage{amsbsy}
\usepackage{graphicx}
\usepackage{bm}
\usepackage{epsfig,epstopdf,url,array}
\usepackage[colorlinks=true, linkcolor=blue, citecolor=red]{hyperref}

\makeatletter
\def\l@subsection{\@tocline{2}{0pt}{2.5pc}{5pc}{}}
\makeatother

\begin{document}

\begin{abstract}
Translating solitons are fundamental singularity models in Mean Curvature Flow(MCF). While translators with transverse periodicity have been extensively studied, those with periodicity parallel to the translation direction—such as Halldorsson's helicoidal surfaces—remain far less understood. In this paper, we systematically study these parallel periodic translators by introducing the geometric framework of \textit{cylindrical ends}. First, by exploiting boundary flux formulas, we establish a novel flux-area inequality that reduces global rigidity to a zero-capacity condition. Consequently, we prove that any complete, properly immersed periodic translator exhibiting at most quadratic area growth must be the trivial vertical plane. Second, we classify the asymptotic geometry of these cylindrical ends. We establish a sharp analytic dichotomy, proving that under a uniform Hessian bound, every properly immersed cylindrical end of a periodic translator must be exactly planar or helicoidal. 
\end{abstract}

\maketitle

\section*{Introduction} 

Translating solitons play a foundational role in the study of Mean Curvature Flow (MCF), arising naturally as the Type II singularity models of the flow. A surface $\tilde{\Sigma} \subset \mathbb{R}^3$ is a translating soliton if it evolves by rigid translation along a constant vector $\vec{V}$, which geometrically requires the mean curvature to satisfy $H = \langle N, \vec{V} \rangle$. While the classification of complete, mean convex translators such as the plane, the bowl soliton, the Grim Reaper cylinder, and the delta-wing is well understood \cite{W,SX,HIMW,HIMW2}, the geometric landscape of translators with infinite topology, symmetry, and periodic structures remains a rich and active area of research.

A vast menagerie of translating solitons with periodic structures has been discovered in recent years, largely driven by powerful desingularization and gluing techniques. However, in the vast majority of these gluing constructions, the directions of periodicity are \textbf{transverse} (though often strictly orthogonal) to the direction of translation. For example, Nguyen \cite{nguyen13,nguyen13JGA,nguyen15} utilizes gluing techniques to construct novel singly and doubly periodic self-translating surfaces under mean curvature flow, notably including her translating tridents. In all these gluing constructions, the key component, which is the Scherk surface component, is always positioned perpendicular to the translating direction. On the other hand, Ilmanen \cite{Ilm} discovered a correspondence between MCF translating solitons and minimal hypersurfaces in weighted Euclidean space. Using this correspondence, Hoffmann et al. \cite{HMW} were able to construct new singly and doubly periodic translating solitons via the Schwarz reflection principle, adapting the construction from classical minimal surface theory.

A major breakthrough in this domain was Halldorsson’s discovery of the family of helicoidal translating solitons \cite{H}. These surfaces possess a global continuous screw symmetry and, crucially, their direction of periodicity is \textbf{parallel} to the translating direction. Later on, Kim-Pyo \cite{kimpyo18} rediscovered the same helicoidal translating solitons via a different ODE reduction. Our main goal in this research is to understand whether Halldorsson's helicoidal surfaces are the only non-trivial translating solitons such that their direction of periodicity is parallel to their translating direction.

In this article, we will always say that $\Sigma \subset \mathbb{R}^3$ is a \textit{periodic translating soliton} or \textit{periodic translator} if it has at least one direction of periodicity that is parallel to the translating direction. Up to a rigid rotation, we may assume without loss of generality that the translation velocity is $\vec{V} = \hat{e}_z \equiv (0,0,1)$. The translator equation then reduces to
\begin{equation}\label{eq:translator}
    H = \langle \hat{e}_z, N \rangle.
\end{equation}

To study the asymptotic behavior of these surfaces, we introduce a novel framework by formally defining \textit{cylindrical ends} for periodic translators (see Definition \ref{def:cylindrical_end}). By parameterizing these ends as angular graphs $\Theta$ in cylindrical coordinates, this framework serves as an MCF analogue to Schoen's regular ends philosophy in classical minimal surface theory \cite{RS}.

For Halldorsson's helicoidal surfaces, if we restrict the surface to a single fundamental period inside a vertical cylinder of radius $r$, the area (per fundamental period) exhibits a cubic growth rate of $\mathcal{O}(r^3)$. This stands in stark contrast to the quadratic area growth of a trivial vertical plane. This sharp divergence in geometric behavior naturally motivates our central inquiry:

\begin{que}\label{que1}
    Are vertical planes the unique periodic translating solitons exhibiting sub-cubic area growth? That is, if the area of a fundamental period grows as $o(r^3)$, is the geometry rigidly forced to be planar?
\end{que}

While the full sub-cubic regime remains an open question, we provide a partial affirmative answer by establishing rigidity for surfaces with at most quadratic area growth:\\

\textbf{Theorem A} (Theorem \ref{rigidity1}) If a complete, properly immersed, periodic translating soliton exhibits at most quadratic area growth (per fundamental period), then it must be a vertical plane. \\

On the other hand, to understand the geometric landscape of periodic translators with more rapid area growth, we must classify their asymptotic behavior. We ask the following question regarding the ends of these surfaces:

\begin{que}\label{classification_of_end}
    Can we exhaustively classify all properly immersed cylindrical ends of periodic translators based on the asymptotic behavior of their angular gradient $\nabla \Theta$?   
\end{que}

By analyzing the angular gradient, we establish a strict geometric dichotomy:\\

\textbf{Theorem B} (Theorem \ref{thm:classification_end_bounded_hessian}) Under a bounded Hessian $|\nabla^2\Theta|\le C$ assumption, there can only be two types of cylindrical ends for a given properly immersed periodic translator: they are either planar ends or helicoidal ends. \\

The novelty of our approach is three-fold. First, we establish a new geometric paradigm by interpreting the asymptotic behavior of periodic translators via the framework of cylindrical ends. Drawing inspiration from the classical minimal helicoid, we translate the geometric constraints of MCF soliton solutions into a rigorous analysis of the angular gradient. This cylindrical end framework assumes less regularity at infinity compare to Schoen's regular end assumption in classical study of minimal surface \cite{RS}.

Second, building upon observations from the recent work of Lynch and Tinaglia \cite{SG}, we further exploit their boundary flux formulas in the periodic setting to establish a flux-area inequality and other important estimates. By connecting curvature energy to radial boundary flux, this inequality allows us to reduce global rigidity to a zero-capacity condition, providing the primary analytic engine to prove Theorem A. 

Third, classifying the cylindrical ends presents a formidable analytical challenge: the leading coefficients of the governing translator equation using our parametrization can blow up, causing a loss of uniform ellipticity that renders classical second-order elliptic PDE tools ineffective. To overcome this and achieve the required gradient estimates, we introduce a novel adaptation of techniques from the theory of the minimal surface equation. By exploiting a rotational Killing vector field to generate a positive Jacobi field on the surface, we successfully adapt interior gradient bounds to the drift Laplacian of the translator. It is precisely this structural PDE control that overcomes the equation's degeneracy and establishes the sharp analytic dichotomy, allowing us to prove Theorem B.

\subsection{Structure of this paper}
The structure of the paper is as follows. In Section~\ref{sec:cyl_end}, we introduce the cylindrical end and the winding number of a cylindrical end. The winding number describes the fundamental structure of a cylindrical end. In Section~\ref{sec:cylindrical_coordinate_computation}, we compute the first fundamental form and the second fundamental form for our parametrization. The translator equation is established here. From the translator equation, we also introduce the energy of a translator and the flux on a single cylindrical end. They play a crucial role in the study of periodic translators. In Section~\ref{sec:area_bound}, we give an upper bound in terms of the growth rate of $\Theta$ and we also give a cubic lower bound in the case with nonzero winding number. Now, we will study the zero winding number case and the nonzero winding number case separately.

In Section~\ref{sec:zero_capacity}, we introduce the zero-capacity condition and show one of our main theorems: If $|\nabla\Theta|$ is bounded on each end, the periodic translator is a plane. In Section~\ref{sec:planar_end}, we turn our attention to the planar end: an end with bounded $|\nabla\Theta|$, and establish the equivalent conditions of the planar end.

The following sections turn our attention to the case where $|\nabla\Theta|$ is unbounded. In Section~\ref{sec:Halldorsson_Helicoid}, we review the only known example given by Halldorsson in \cite{H} and compute its asymptotic behavior. From this, we define the helicoidal end. In Section~\ref{sec:classification}, we show the other main theorem: under the bounded Hessian condition, the planar end and the helicoidal end are the only possibilities.

\subsection{Notations}
In this paper, let $\tilde{\Sigma}^2 \subset \mathbb{R}^3$ be a surface periodic in the $z$-direction with minimal period $\tilde{L}$. For any period $L$, we let $\tilde{\Sigma}_L = \tilde{\Sigma} \cap \{0 < z < L\}$ denote the fundamental piece of $\tilde{\Sigma}$. We use $N$ to denote the unit normal vector field on $\tilde{\Sigma}$ and on any open subset of $\tilde{\Sigma}$.

We study the asymptotic behavior of the surface outside a large vertical cylinder. Let $C_r = \{(x,y,z) \mid x^2+y^2=r^2\}$ denote the cylinder of radius $r$, and let $B_r = \{(x,y,z) \mid x^2+y^2<r^2\}$ denote the solid interior region. If the translator is properly immersed, it has at most finitely many ends. An end of $\tilde{\Sigma}$, denoted by $\Sigma$, is a connected component of $\tilde{\Sigma} \setminus B_r$ for a sufficiently large $r$. Note that while the full surface $\tilde{\Sigma}$ is complete, an end $\Sigma$ typically has a non-empty boundary lying on $C_r$. Similarly, if $L$ is a period of $\Sigma$, we let $\Sigma_L = \Sigma \cap \{0 < z < L\}$ denote its fundamental piece.

When the normal vector $N$ is not parallel to the radial vector $\hat{e}_r$, the intersection of $\Sigma$ with the cylinder $C_r$ is a regular curve. We denote this curve, or a connected component of it, by $\gamma_r$. Along $\gamma_r$, we let $\nu$ denote the outward unit conormal vector.

We employ standard cylindrical coordinates $(r, \theta, z)$ on $\mathbb{R}^3$, where $(x,y,z) = (r\cos\theta, r\sin\theta, z)$. Away from the $z$-axis, let the positively oriented orthonormal frame be denoted as
\begin{equation}\label{eq:cylidrical_frame}
    \hat{e}_r=(\cos\theta,\sin\theta,0), \quad \hat{e}_\theta=(-\sin\theta,\cos\theta,0), \quad \hat{e}_z=(0,0,1).
\end{equation}

Let $\bar{\nabla}$ denote the gradient operator of the ambient space $\mathbb{R}^3$. We use $\nabla$ and $\Delta$ to denote the gradient and the Laplace-Beltrami operator with respect to the coordinates $(r,z)$. The intrinsic differential operators on $\Sigma$ are denoted by $\nabla_\Sigma$ and $\Delta_\Sigma$, respectively. For surface geometry, $d\mu$ denotes the area element on the surface, and $ds$ denotes the length element along a curve.

Finally, we utilize standard asymptotic notations ($\mathcal{O}$, $o$, and $\Omega$) to describe the behavior as $r$ goes to infinity:
\begin{itemize}
    \item $f(r,z) = \mathcal{O}(g(r))$: There exist $\bar{r}>0$ and $C>0$ such that $|f(r,z)| \leq Cg(r)$ for all $r > \bar{r}$ and all $z$.
    \item $f(r,z) = o(g(r))$: $\lim_{r\to\infty} \frac{f(r,z)}{g(r)} = 0$ uniformly for all $z$.
    \item $f(r,z) = \Omega(g(r))$: There exist $\bar{r}>0$ and $C>0$ such that $f(r,z) \geq Cg(r)$ for all $r > \bar{r}$ and all $z$.
\end{itemize}

\subsection*{AI disclosure:}
During the preparation of this work, the authors utilized Gemini to assist in drafting, structuring the manuscript, and brainstorming certain intermediate proof steps and technical arguments. The core geometric ideas, theoretical framework, and primary formulations were independently conceived by the authors. All AI-assisted suggestions and intermediate proofs were rigorously verified, recalculated, and established by the authors, who assume full responsibility for the mathematical correctness and integrity of the final manuscript.

\section{Cylindrical ends}\label{sec:cyl_end}
In this paper, we focus on translating solitons that are periodic in the $z$-direction. To systematically study their asymptotic geometry, we introduce a novel framework centered on the concept of a \textit{cylindrical end}. This notion serves as an mean curvature flow analogue to Schoen's regular ends philosophy for classical minimal surfaces \cite{RS}. Let $\tilde{L} \geq 0$ denote the minimal period of $\tilde{\Sigma}$. The degenerate case $\tilde{L}=0$ implies that $\tilde{\Sigma}$ is a cylinder invariant under continuous vertical translations. For a translator in the $z$-direction, this invariance forces $\langle N,\hat{e}_z\rangle = 0$, which reduces the translator equation to $H=0$. The only complete surface satisfying this condition is the trivial vertical plane. As this planar case is geometrically trivial, we hereafter restrict our study strictly to surfaces with a positive minimal period, $\tilde{L}>0$.
\begin{defn}\label{def:cylindrical_end}
    A \textbf{cylindrical end} $\Sigma$ is a connected component of $\tilde{\Sigma}\setminus B_{r_0}$ for a sufficiently large $r_0$. Let $N$ be the normal vector of $\Sigma$. The end must satisfy the following conditions:
    \begin{itemize}
    \item The end is \textbf{diffeomorphic to a half-plane with its boundary lying on $C_{r_0}$}.
    \item $\langle N, \hat{e}_\theta\rangle\neq 0$.
    \end{itemize}
    This means a cylindrical end has a cylindrical parametrization $\theta=\Theta(r,z)$. 
\end{defn}
The conditions also ensure that $\tilde{\Sigma}\cap C_r$ is a curve which can be parametrized by $z$. 
\begin{rmk}
    If $\Sigma$ is the bowl soliton, the cylindrical ends should be diffeomorphic to $\mathbb{R}^2$ minus a disk. We do not know if there is any translator which looks like an infinite tower of bowl solitons desingularized inside a cylinder. Similarly, if $\Sigma$ is the $\Delta$-wing soliton, each end should look like half of a tilted grim reaper. Again, we do not know if there is an infinite tower of these. The end is diffeomorphic to a half-plane with its boundary lying on $C_r$, but not as a function of $z$ from $-\infty$ to $\infty$.
\end{rmk}

For $r>r_0$, the intersection of a cylindrical end $\Sigma$ with $C_{r}$ is a curve $\gamma^{r}$ on $C_{r}$. Under the assumptions above, this curve can be parametrized by $z$. We can write $\gamma^r(0)=r(\cos\theta^r(0),\sin\theta^r(0),0)$ for some $\theta(0)$. We continuously define $\theta^r$ such that 
\begin{equation}
    \gamma^r(z)=r(\cos\theta^r(z),\sin\theta^r(z),0)+(0,0,z).
\end{equation}
\begin{lem}
    On a periodic translator $\tilde{\Sigma}$ with period $\tilde{L}$, there exist $q\in\mathbb{N}$ and $m\in\mathbb{Z}$, which are independent of $r$, such that for all $r>r_0$, we have $\theta^r(q\tilde{L})-\theta^r(0)=2m\pi$.
\end{lem}
\begin{proof}
$C_r\cap \tilde{\Sigma}$ is a discrete set of curves; therefore, $\{z=0\}\cap C_r\cap \tilde{\Sigma}$ is a set of discrete points. Let these points be $r(\cos\theta^r_i(0),\sin\theta^r_i(0),0)$ for $0\leq i\leq q-1$, with $\theta^r_0=\theta^r$, and assume all points are numbered counterclockwise. As in the definition, we can define $\theta^r_i(z)$ similarly.

Since $\{r(\cos\theta^r_i(0),\sin\theta^r_i(0),0)\}_{i=0}^{q-1}=\{r(\cos\theta^r_i(\tilde{L}),\sin\theta^r_i(\tilde{L}),0)\}_{i=0}^{q-1}$, and no two points can coincide as $z$ varies from $0$ to $\tilde{L}$, we can conclude that this induces a cyclic permutation; thus, there exists $s\in\{0,1,\dots, q-1\}$ such that $(\cos\theta^r_i(\tilde{L}),\sin\theta^r_i(\tilde{L}))=(\cos\theta^r_{i+s}(0),\sin\theta^r_{i+s}(0))$, where the indices are taken modulo $q$. Note that since $s$ is discrete, it is independent of $r$ for any $r>r_0$.

Therefore, $(\cos\theta^r_i(q\tilde{L}),\sin\theta^r_i(q\tilde{L}))=(\cos\theta^r_{i+qs}(0),\sin\theta^r_{i+qs}(0))=(\cos\theta^r_{i}(0),\sin\theta^r_{i}(0))$. Hence, there exists $m\in\mathbb{Z}$ such that $\theta^r(q\tilde{L})-\theta^r(0)=2m\pi$. Again, since $m$ is discrete, it is independent of $r$.
\end{proof}

From the lemma, on the cylindrical ends, as $z$ goes from $0$ to $q\tilde{L}$, the angle $\theta$ changes by $2m\pi$. Let $L$ be the least common period of all ends. This will also be the period of the complete translator $\tilde{\Sigma}$. From now on, we use $L$ as the period.

\begin{defn}
    We define the \textbf{winding number} of the end $\Sigma$ as $z$ goes from $0$ to $L$ to be the integer $m\in \mathbb{Z}$ such that $\theta^r(L)-\theta^r(0)=2m\pi$ on $\Sigma$.
\end{defn}

If the winding number $m$ is negative, we can reflect the translator $\tilde{\Sigma}$ and also the end $\Sigma$ with respect to the $xz$-plane; the resulting surface is also a translating soliton in the $z$-direction with a positive winding number. From now on, we assume the winding number $m$ is either positive or $0$.

\begin{rmk}
    For the helicoidal surfaces in \cite{H}, if the surface is symmetric with respect to the $z$-axis and $\tilde{L}$ is the period of the translator, then the period $L$ of a single end is $L=2\tilde{L}$ instead of just $\tilde{L}$. However, if the surface is not symmetric, the period of a single end is the same as that of the complete translator $\tilde{\Sigma}$, namely $L=\tilde{L}$.
\end{rmk}

\section{Computation of geometric quantities in cylindrical coordinates}\label{sec:cylindrical_coordinate_computation}
In Definition \ref{def:cylindrical_end}, a cylindrical end can be expressed as a cylindrical graph $\theta=\Theta(r,z)$. We shall compute a few important geometric quantities and boundary flux formulas in this section. In the cylindrical coordinates, recall that $\{\hat{e}_r,\hat{e}_\theta,\hat{e}_z\}$ is the positively oriented orthonormal frame (see \eqref{eq:cylidrical_frame}). The parametrization of the end can be given by
\begin{equation}
    \mathbb{X}(r,z)=(r\cos\Theta(r,z),r\sin\Theta(r,z),z)=r\hat{e}_r+z\hat{e}_z.
\end{equation}

Therefore,
\begin{equation}
\begin{split}
    \mathbb{X}_r&=\hat{e}_r+r\Theta_r \hat{e}_\theta, \quad \mathbb{X}_z =r\Theta_z \hat{e}_\theta+\hat{e}_z.\\
\end{split}    
\end{equation}
The first fundamental form is given by
\begin{equation}
\begin{split}
    g_{11}&=1+r^2\Theta_r^2,\quad g_{12}=r^2\Theta_r\Theta_z,\quad g_{22}=1+r^2\Theta_z^2.
\end{split}
\end{equation}
Here, we use 
\begin{equation}\label{def:v}
    v=\sqrt{g_{11}g_{22}-g_{12}^2}=\sqrt{1+r^2(\Theta_r^2+\Theta_z^2)}
\end{equation}
to denote the area element in these coordinates. The unit normal vector field is 
\begin{equation}\label{gauss map}
    N= \frac{r\Theta_r \hat{e}_r-\hat{e}_\theta+r\Theta_z \hat{e}_z}{v}.
\end{equation}

The relation between the intrinsic gradient and the coordinate gradient of $\Theta$ is given by
\begin{equation}
    |\nabla^\Sigma\Theta|^2 =g^{ij}\Theta_i\Theta_j =\frac{\Theta_r^2+\Theta_z^2}{v^2}=\frac{|\nabla\Theta|^2}{1+r^2|\nabla\Theta|^2}.
\end{equation}
Therefore,
\begin{equation}\label{eq:ex_grad_to_in_grad}
    |\nabla\Theta|^2=\frac{|\nabla^\Sigma\Theta|^2}{1-r^2|\nabla^\Sigma\Theta|^2}.
\end{equation}

The conormal $\nu$ along the boundary of the cylindrical end (i.e., $\partial(\Sigma\backslash B_r)$) is the normalization of the tangential gradient $\nabla_\Sigma r$. First, we compute the squared magnitude
\begin{equation}\label{eq:nabla_r}
    |\nabla_\Sigma r|^2 = 1 - \langle \hat{e}_r, N \rangle^2 =\frac{1+r^2\Theta_z^2}{v^2}.
\end{equation}
The unit outward conormal is therefore:
\begin{equation}\label{eq:conormal}
\begin{split}
    \nu &= \frac{\nabla_\Sigma r}{|\nabla_\Sigma r|}=\frac{\hat{e}_r - \langle \hat{e}_r, N \rangle N}{\sqrt{1 - \langle \hat{e}_r, N \rangle^2}}=\frac{(1-r^2\Theta_z^2)\hat{e}_r+r\Theta_r\hat{e}_\theta-r^2\Theta_r\Theta_z\hat{e}_z}{v\sqrt{1+r^2\Theta_z^2}}.
\end{split}  
\end{equation}

The second fundamental form is given by
\begin{equation}
\begin{split}
    a_{11}&=\langle N,\mathbb{X}_{rr}\rangle =-\frac{r^2\Theta_r^3+2\Theta_r+r\Theta_{rr}}{v},\\
    a_{12}&=\langle N,\mathbb{X}_{rz}\rangle =-\frac{r^2\Theta_r^2\Theta_z+\Theta_z+r\Theta_{rz}}{v},\\
    a_{22}&=\langle N,\mathbb{X}_{zz}\rangle =-\frac{r^2\Theta_r\Theta_z^2+r\Theta_{zz}}{v}.
\end{split}
\end{equation}

The mean curvature is given by
\begin{equation}
\begin{split}
    H &=-\frac{r\left((1 + r^2 \Theta_z^2) \Theta_{rr} - 2r^2 \Theta_r \Theta_z \Theta_{rz} + (1 + r^2 \Theta_r^2) \Theta_{zz}\right) + (1+v^2) \Theta_r }{v^3}.
\end{split} 
\end{equation}
Note that the mean curvature can be written in divergence form as follows:
\begin{equation}\label{eq:meancurvature_div}
    H=-\frac{1}{r}\partial_r\left(\frac{r^2\Theta_r}{v}\right)-\partial_z\left(\frac{r\Theta_z}{v}\right).
\end{equation}
The translator equation $H=\langle \hat{e}_z,N\rangle$ is given by
\begin{equation}\label{eq:translator_theta_eqn}
    (1 + r^2 \Theta_z^2) \Theta_{rr} - 2r^2 \Theta_r \Theta_z \Theta_{rz} + (1 + r^2 \Theta_r^2) \Theta_{zz} + \frac{1}{r}(1+v^2) \Theta_r =  -v^2 \Theta_z.
\end{equation}
Recall that $HN=\Delta_\Sigma\mathbb{X}$ where $\mathbb{X}$ is the position vector of points on the surface. 
\begin{lem}
    Let $S\subset\tilde{\Sigma}$ be a compact surface with boundary.
\begin{equation}\label{stokes}
\begin{split}
    \int_S H^2\, d\mu&= \int_{\partial S} \langle \tilde{\nu},\hat{e}_z\rangle\, ds,
\end{split}
\end{equation}
where $\tilde{\nu}$ is the outward unit conormal vector of $\partial S$.
\end{lem}
\begin{proof}
\begin{equation}
\begin{split}
    \int_S H^2\, d\mu&=\int_S H\langle N,\hat{e}_z\rangle\, d\mu=\int_S \langle HN,\hat{e}_z\rangle\,d\mu\\
    &=\int_S \Delta_\Sigma\langle \mathbb{X},\hat{e}_z\rangle\, d\mu=\int_{\partial S} \frac{\partial}{\partial \tilde{\nu}}\langle \mathbb{X},\hat{e}_z\rangle\, ds= \int_{\partial S} \langle \tilde{\nu},\hat{e}_z\rangle\, ds.
\end{split}
\end{equation}
\end{proof}

Recall that $L$ is a period of $\tilde{\Sigma}$, and let $\tilde{\Sigma}_{L}=\tilde{\Sigma}\cap\{0<z<L\}$ be its fundamental domain. Choosing $S$ to be a fundamental piece of the periodic translator in the cylinder $B_r$, which is $\tilde{\Sigma}_L\cap B_r$. By periodicity, $\tilde{\nu}|_{z=L}=-\tilde{\nu}|_{z=0}$, so the upper boundary term and the bottom boundary term cancel each other. Define the \textbf{curvature energy} on the complete translator $\tilde{\Sigma}$ to be
\begin{equation}\label{eq:energy}
\begin{split}
    E(r)=\int_{\tilde{\Sigma}_{L}\cap B_r} H^2\, d\mu= \int_{\tilde{\Sigma}_{L}\cap C_r} \langle \nu,\hat{e}_z\rangle\, ds,
\end{split}
\end{equation}
where $\nu$ is the conormal on the boundary $\tilde{\Sigma}\cap C_r$ as computed in \eqref{eq:conormal}.

Therefore, on a cylindrical end $\Sigma$ with period $L>0$, noting that $ds=|\mathbb{X}_z|dz=\sqrt{1+r^2\Theta_z^2}\,dz$, we define the \textbf{boundary flux} at $r$ as
\begin{equation}\label{eq:flux}
    F(r)=\int_{\Sigma_L \cap C_r}\langle\nu,\hat{e}_z\rangle ds=-\int_0^L\frac{r^2\Theta_r\Theta_z}{v}dz.
\end{equation}
If we restrict this to the part of the end from $r_0$ to $r$, we have
\begin{equation}
    \int_{\Sigma_L\cap (B_r\setminus B_{r_0})} H^2\, d\mu=F(r)-F(r_0).
\end{equation}
From the coarea formula, the derivative of the flux is
\begin{equation}\label{eq:flux_diff}
    F'(r)=\int_{\Sigma_L\cap C_r}\frac{H^2}{|\nabla_\Sigma r|} ds =\int_0^L \frac{r^2\Theta_z^2}{v}\,dz.
\end{equation}
Note that if $\{\Sigma_i\}_{i=1}^k$ denotes the set of ends of $\tilde{\Sigma}$ and we use $F_i(r)$ to denote the boundary flux at the cylindrical end $\Sigma_i$, we have $E(r)=\sum_{i=1}^kF_i(r)$ and therefore $E'(r)=\sum_{i=1}^k(F_i)'(r)$.

The flux $F(r)$ is closely related to the area. Let $A(r)$ denote the area of the fundamental piece $\Sigma_L \cap B_r$, where $\Sigma_L=\Sigma\cap\{0\leq z\leq L\}$. We have
\begin{equation}\label{eq:area_diff}
    A(r)=\int_{r_0}^r\left(\int_0^L v\, dz\right)\,dr, \quad A'(r)=\int_0^L v\,dz.\\
\end{equation}

\begin{lem}\label{lem:flux_area_diff_ineq} 
For $r\geq r_0$, the following inequalities hold:
\begin{equation}\label{eq:diff_ineq}
     4\pi^2 m^2 r^2\leq F'(r) A'(r),
\end{equation}
\begin{equation}\label{eq:diff_ineq_new}
    F(r)^2 \leq F'(r)A'(r).
\end{equation}
\end{lem}

\begin{proof}
    From the definition of the winding number $m$, Equation \eqref{eq:flux_diff}, and Equation \eqref{eq:area_diff}, we have
\begin{equation}\nonumber
    (2m\pi)^2=\left(\int_0^L\Theta_z\,dz\right)^2\leq\left(\int_0^L\frac{r^2\Theta_z^2}{v}\,dz\right)\left(\int_0^L\frac{v}{r^2}\,dz\right)=F'(r)\frac{A'(r)}{r^2},
\end{equation}
using the Cauchy-Schwarz inequality. From this, we obtain inequality \eqref{eq:diff_ineq}.

To prove \eqref{eq:diff_ineq_new}, we use the definition of the flux \eqref{eq:flux} and note that $\left|\frac{r\Theta_r}{v}\right|\leq 1$. We then have
\begin{equation}\nonumber
    F(r)^2 = \left(\int_0^L\frac{r^2\Theta_r\Theta_z}{v}dz\right)^2\leq \left(\int_0^L|r\Theta_z|dz\right)^2\leq\left(\int_0^L\frac{r^2\Theta_z^2}{v}\,dz\right)\left(\int_0^L v\,dz\right)= F'(r)A'(r),
\end{equation}
where the last step follows from the Cauchy-Schwarz inequality.

\end{proof}

\section{Area Bounds for Periodic Translators}\label{sec:area_bound}
In this section, we establish the area growth of periodic cylindrical ends in terms of the growth rate of $\Theta$.

\begin{thm}\label{area_growth} Let $\Sigma$ be a cylindrical end of a translator with vertical period $L$. If $\Theta=\mathcal{O}(r^\gamma)$ with $\gamma \geq 0$, then
\begin{equation}\nonumber
    A(r) = \mathcal{O}(r^{\gamma+2}).
\end{equation}
If, moreover, the mean curvature satisfies $H=\mathcal{O}(r^{-1})$, then this area growth bound can be sharpened to $A(r)=\mathcal{O}(r^{\gamma+1})$.
\end{thm}

\begin{proof}
Equation \eqref{eq:meancurvature_div} is the translator equation in divergence form. Let $\eta(r)$ be a cutoff function on $[r_0, 2\hat{r}]$ with $0\leq\eta\leq 1$, $\eta = 1$ for $r\in[r_0, \hat{r}]$, $\eta(2\hat{r}) = 0$, and $|\eta'(r)| \leq \frac{2}{\hat{r}}$. Multiplying \eqref{eq:meancurvature_div} by the test function $\Phi(r,z) = \eta^2(r)\Theta(r,z)$ and integrating over $\mathcal{C} = [r_0, 2\hat{r}] \times [0, L]$ yields
\begin{equation}\nonumber
    \iint_{\mathcal{C}} \left[ -\partial_r\left(\frac{r^2\Theta_r}{v}\right) - r\partial_z\left(\frac{r\Theta_z}{v}\right) \right] \eta^2 \Theta \,dz\,dr = \iint_{\mathcal{C}} \eta^2 \Theta \frac{r^2\Theta_z}{v} \,dz\,dr.
\end{equation}
We apply integration by parts to transfer the derivatives to the test function. For the $r$-derivative, the boundary term at $r=2\hat{r}$ vanishes since $\eta(2\hat{r})=0$, leaving only a boundary term at $r_0$:
\begin{equation}\nonumber
\begin{split}
    \iint_{\mathcal{C}} &\left( \eta^2\Theta_r + 2\eta\eta'\Theta \right) \frac{r^2\Theta_r}{v} \,dz\,dr + \iint_{\mathcal{C}} \eta^2\Theta_z \frac{r^2\Theta_z}{v} \,dz\,dr \\
&= \iint_{\mathcal{C}} \eta^2 \Theta \frac{r^2\Theta_z}{v} \,dz\,dr + \int_{r_0}^{2\hat{r}} \left[ \eta^2\Theta \frac{r^2\Theta_z}{v} \right]_{z=0}^{z=L} \,dr -\left.\int_0^L \frac{r^2\Theta_r}{v}\Theta\, dz\right|_{r=r_0}.
\end{split}
\end{equation}

Using the identity $r^2(\Theta_r^2 + \Theta_z^2) = v^2 - 1$, the gradient terms on the left-hand side group as $\frac{v^2 - 1}{v} = v - \frac{1}{v}$. Rearranging this to isolate the integral of the area element $v$, we obtain the identity
\begin{equation} \label{eq:caccioppoli_v}
\begin{split}
\iint_{\mathcal{C}} \eta^2 v \,dz\,dr =& \iint_{\mathcal{C}}\frac{\eta^2}{v} \,dz\,dr+\int_{r_0}^{2\hat{r}} \left[ \eta^2\Theta \frac{r^2\Theta_z}{v} \right]_{z=0}^{z=L} \,dr + \iint_{\mathcal{C}} \eta^2 \Theta \frac{r^2\Theta_z}{v} \,dz\,dr\\
&-\iint_{\mathcal{C}} 2\eta\eta'\Theta \frac{r^2\Theta_r}{v} \,dz\,dr -\left.\int_0^L \frac{r^2\Theta_r}{v}\Theta\, dz\right|_{r=r_0}.
\end{split}
\end{equation}

We now estimate each term using $\frac{1}{v} \leq 1$, $\left|\frac{r\Theta_z}{v}\right| \le 1$, $\left|\frac{r\Theta_r}{v}\right| \le 1$, together with $|\Theta|=\mathcal{O}(r^\gamma)$. For the first term in Equation \eqref{eq:caccioppoli_v},
\begin{equation}\nonumber
\begin{split}
    \iint_{\mathcal{C}} \frac{\eta^2}{v} \,dz\,dr\leq \iint_{\mathcal{C}}1\,dx\,dr=L(2\hat{r}-r_0)=\mathcal{O}(\hat{r}).
\end{split} 
\end{equation}
For the second term in Equation \eqref{eq:caccioppoli_v}, using $\Theta(r,L) - \Theta(r,0) = 2m\pi$ and $\Theta_z(r,z)=\Theta_z(r,z+L)$, we have
\begin{equation}\nonumber
\begin{split}
    \left|\int_{r_0}^{2\hat{r}} \left[ \eta^2\Theta \frac{r^2\Theta_z}{v} \right]_{z=0}^{z=L} \,dr\right| &=\left| \int_{r_0}^{2\hat{r}} 2m\pi \eta^2 r\frac{r\Theta_z(r,0)}{v(r,0)} \,dr \right| \leq 2m\pi \int_{r_0}^{2\hat{r}} r \,dr = \mathcal{O}(\hat{r}^2).
\end{split} 
\end{equation}
For the third term in Equation \eqref{eq:caccioppoli_v}, since $\Theta=\mathcal{O}(r^\gamma)$,
\begin{equation}\nonumber
    \left|\iint_{\mathcal{C}} \eta^2 \Theta \frac{r^2\Theta_z}{v} \,dz\,dr\right| \leq \iint_{\mathcal{C}} |\Theta| \cdot r \left| \frac{r\Theta_z}{v} \right| \,dz\,dr \leq L \int_{r_0}^{2\hat{r}} r|\Theta| \,dr = \mathcal{O}(\hat{r}^{\gamma+2}).
\end{equation}
The fourth term in Equation \eqref{eq:caccioppoli_v} is supported on $[\hat{r},2 \hat{r}]$ where $|\eta'| \leq \frac{2}{\hat{r}}$, giving
\begin{equation}\nonumber
\begin{split}
    \left|\iint_{\mathcal{C}} 2\eta\eta'\Theta \frac{r^2\Theta_r}{v} \,dz\,dr\right| &\leq \int_{\hat{r}}^{2\hat{r}} \int_0^L 2\cdot 1\cdot \frac{4}{\hat{r}}\cdot  |\Theta| \cdot r \cdot 1 \,dz\,dr = \mathcal{O}(\hat{r}^{\gamma+1}).
\end{split}
\end{equation}

Returning to the left-hand side of Equation \eqref{eq:caccioppoli_v}, since $\eta = 1$ on $[r_0, \hat{r}]$,
\begin{equation}\nonumber
    \iint_{\mathcal{C}} \eta^2 v \,dz\,dr \geq \int_{r_0}^{\hat{r}} \left( \int_0^L v \,dz \right) \,dr = A\left(\hat{r}\right).
\end{equation}
Substituting the bounds into Equation \eqref{eq:caccioppoli_v} yields $A\left(\hat{r}\right) =\mathcal{O}(\hat{r}^{\gamma+2})$.

If $H=\langle \hat{e}_z,N\rangle=\frac{r\Theta_z}{v}=\mathcal{O}(r^{-1})$, then the second and the third terms have sharper estimates:
\begin{equation}\nonumber
\begin{split}
    \left|\int_{r_0}^{2\hat{r}} \left[ \eta^2\Theta \frac{r^2\Theta_z}{v} \right]_{z=0}^{z=L} \,dr\right| &\leq \int_{r_0}^{2\hat{r}} r \left| H \right| |2m\pi| \,dr = \mathcal{O}(\hat{r}^1),\\
    \left|\iint_{\mathcal{C}} \eta^2 \Theta \frac{r^2\Theta_z}{v} \,dz\,dr\right| &\leq \iint_{\mathcal{C}} |\Theta| \cdot r \left| H \right| \,dz\,dr = \mathcal{O}(\hat{r}^{\gamma+1}).
\end{split}
\end{equation}
In this case, we obtain an improved upper bound.
\end{proof}

While the previous theorem establishes an area upper bound, for cylindrical ends with a non-zero winding number, the area conversely has a lower bound.
\begin{thm}\label{thm:cubic_lower_bound}
Let $\Sigma$ be a cylindrical end with vertical period $L$ and a non-zero winding number $m \geq 1$. There exists $r_1>r_0$ such that for all $r>r_1$, 
\begin{equation}\nonumber
    \frac{A(r)}{r^3}\geq\frac{3\pi m}{32}.
\end{equation}
\end{thm}
\begin{proof} 
Taking the square root of inequality \eqref{eq:diff_ineq} and integrating both sides over $[r,2r]$, we obtain
    \begin{equation}\nonumber
        \int_r^{2r} 2m\pi s \, ds \le \int_r^{2r} \sqrt{F'(s)A'(s)} \, ds.
    \end{equation}
Applying the Cauchy-Schwarz inequality again,
\begin{equation}\nonumber
    3\pi m r^2 \le \left( \int_r^{2r} A'(s) \, ds \right)^{1/2} \left( \int_r^{2r} F'(s) \, ds \right)^{1/2} = \sqrt{A(2r) - A(r)} \sqrt{F(2r) - F(r)}.
\end{equation}
Squaring both sides and using $A(2r) - A(r) \leq A(2r)$, we obtain the relation
\begin{equation} \label{eq:dyadic_relation}
9\pi^2 m^2 r^4 \leq A(2r)(F(2r) - F(r)).
\end{equation}

In the case where $\lim_{r\to\infty}F(r)<\infty$, we have $\lim_{r \to \infty} (F(2r) - F(r)) = 0$. Isolating the area in relation \eqref{eq:dyadic_relation} and dividing by $r^3$ yields
\begin{equation}\nonumber
    \frac{A(2r)}{r^3} \geq \frac{9\pi^2 m^2 r}{F(2r) - F(r)}.
\end{equation}
As $r$ goes to infinity,
\begin{equation}\nonumber
    \lim_{r \to \infty} \frac{A(2r)}{r^3} \geq \lim_{r \to \infty} \frac{9\pi^2 m^2 r}{F(2r) - F(r)} = \infty. 
\end{equation}

Now, we consider the case where $\lim_{r\to\infty}F(r)=\infty$. Since $F'(r) = \int_0^L\frac{r^2\Theta_z^2}{v}\,dz \geq 0$, the flux $F(r)$ is non-decreasing. There exists a radius $r_1\geq r_0$ such that $F(r) > 0$ for all $r \geq r_1$. Consequently, for $r \geq r_1$, we have $F(2r) - F(r) \leq F(2r)$. Equation \eqref{eq:dyadic_relation} yields
\begin{equation}\nonumber
    9\pi^2 m^2 r^4 \le A(2r)(F(2r) - F(r)) \le A(2r)F(2r).
\end{equation}

To bound $F(2r)$ from above, we use inequality \eqref{eq:diff_ineq_new} to obtain $\frac{1}{A'(s)} \le \frac{F'(s)}{F(s)^2}$. Recognizing the right side as $-\frac{d}{ds}\left(\frac{1}{F(s)}\right)$, we integrate over $[r, 2r]$ for any $r\geq r_1$:
\begin{equation}\nonumber
    \int_r^{2r} \frac{1}{A'(s)} \, ds \leq \frac{1}{F(r)} - \frac{1}{F(2r)} \leq \frac{1}{F(r)}.
\end{equation}

Applying the Cauchy-Schwarz inequality,
\begin{equation}\nonumber
    r^2 = \left( \int_r^{2r} 1 \, ds \right)^2 \le \left( \int_r^{2r} A'(s) \, ds \right) \left( \int_r^{2r} \frac{1}{A'(s)} \, ds \right) \le A(2r) \left( \frac{1}{F(r)} \right).
\end{equation}
Therefore, $F(r) \leq \frac{A(2r)}{r^2}$, and we have $F(2r) \leq \frac{A(4r)}{4r^2}$.
Hence,
\begin{equation}\nonumber
    \frac{9\pi^2 m^2 r^4}{A(2r)} \leq F(2r) \leq \frac{A(4r)}{4r^2}.
\end{equation}
Rearranging the equation and noting that $A(r)$ is increasing yields
\begin{equation}\nonumber
    36\pi^2 m^2 r^6 \leq A(2r)A(4r) \leq A(4r)^2.
\end{equation}
This provides $A(4r) \geq 6\pi m r^3$ for all $r>r_1$. Letting $\tilde{r} = 4r$, this equates to 
\begin{equation}\nonumber
    A(\tilde{r}) \geq \frac{6\pi m}{64} \tilde{r}^3 = \frac{3\pi m}{32} \tilde{r}^3
\end{equation}
for any $\tilde{r}>4r_1$.

\end{proof}

\begin{rmk} \label{rmk:geometric_intuition_and_rigidity}
    As an immediate consequence, any cylindrical end exhibiting sub-cubic area growth, $A(r) = o(r^3)$, is topologically forced to have zero winding number. 
\end{rmk}

\section{Bounded gradient: Planar ends and the rigidity of complete translators}\label{sec:zero_capacity}
The behavior of cylindrical ends depends on whether $|\nabla\Theta|$ is bounded or unbounded. Here and in the following section, we focus on the bounded case.
\begin{defn}\label{def:planar_end}
    A cylindrical end of a periodic translator $\Sigma$ is said to be a \textbf{planar end} if its $|\nabla\Theta|$ is bounded.
\end{defn}

\begin{thm}[Rigidity under Zero Capacity]\label{rigidity1}
For a complete translator $\tilde{\Sigma}$, let $\tilde{A}(r)$ be the area of the fundamental piece $\tilde{\Sigma}_L\cap B_r$. The periodic translator $\tilde{\Sigma}$ satisfies the zero-capacity condition if
\begin{equation}\label{zero_capacity_condition}
    \int_{r_0}^\infty \frac{1}{\tilde{A}'(r)} \, dr = \infty.
\end{equation}
In this case, the curvature energy, defined in \eqref{eq:energy}, satisfies $E(r) \equiv 0$, and $\tilde{\Sigma}$ must be a vertical plane. 
\end{thm}

\begin{proof}
Let $\{\Sigma_i\}_{i=1}^k$ be the cylindrical ends of $\tilde{\Sigma}$ and $F_i(r)$ be the corresponding flux on each end. By the relation between the energy \eqref{eq:energy} and the flux of each end \eqref{eq:flux}, we have
\begin{equation}\nonumber
   E(r) = \sum_{i=1}^k F_i(r), \quad E'(r)=\sum_{i=1}^kF_i'(r).
\end{equation}
From inequality \eqref{eq:diff_ineq_new}, $F_i(r)^2 \leq F_i'(r)A_i'(r)$. Here, $A_i'(r)$ is the rate of change of the area on the $i$-th end with respect to $r$. Letting $\tilde{A}(r)$ be the area of $\tilde{\Sigma}_L\cap B_r$, we have for all $r>r_0$, $\tilde{A}(r)=A_{r_0}+\sum_{i=1}^k A_i(r)$ and $\tilde{A}'=\sum_{i=1}^k A_i'$. Therefore, 
\begin{equation}\nonumber
\begin{split}
    E(r)^2 &\leq k \sum_{i=1}^k F_i^2\leq k\sum_{i=1}^k F_i'A_i'\leq  k\left(\sum_{i=1}^k F_i'\right)\left(\sum_{i=1}^kA_i'\right)=kE'(r)\tilde{A}'(r).
\end{split}
\end{equation}
Here, we use the fact that each $F_i'>0$ and $A_i'>0$.

Assume for the sake of contradiction that $H \not\equiv 0$. This means there exists $r_1>0$ such that $E(r) > 0$ for $r\geq r_1$. Rearranging the inequality above yields
\begin{equation}\nonumber
    \frac{1}{\tilde{A}'(r)} \leq k\frac{E'(r)}{E(r)^2}.
\end{equation}
Integrating both sides from $r_1$ to $r$, we obtain
\begin{equation}\nonumber
    \int_{r_1}^r \frac{1}{\tilde{A}'(s)} \, ds \leq k \int_{r_1}^r \frac{E'(s)}{E(s)^2} \, ds = \frac{k}{E(r_1)} - \frac{k}{E(r)} \leq \frac{k}{E(r_1)}.
\end{equation}
The right-hand side is bounded above by $\frac{k}{E(r_1)}$. However, by the zero-capacity hypothesis, the left-hand side diverges to infinity as $r$ goes to infinity. This is a contradiction. Consequently, $H \equiv 0$ everywhere. A minimal translating soliton can only be a plane. 
\end{proof}

\begin{rmk}
    The inequality in the proof can be improved to $E(r)^2\leq E'(r)\tilde{A}'(r)$ by using Hölder's inequality for the integration on $E$ directly..
\end{rmk}

Certain specific growth rates of $\Theta$ or $\nabla\Theta$ imply the zero-capacity condition \eqref{zero_capacity_condition}, as stated in the following corollary. This partially answers Question \ref{que1}.

\begin{cor}\label{bounded_grad_rigidity}
Any complete, properly immersed, periodic translator $\tilde{\Sigma}$ with all its cylindrical ends satisfying either
\begin{itemize}
    \item[(i)] $A'(r)=\mathcal{O}(r)$
    \item[(ii)] $|\nabla\Theta|=\mathcal{O}(1)$
    \item[(iii)] $|\Theta|=\mathcal{O}(1)$
\end{itemize}
can only be a vertical plane. 
\end{cor}

\begin{proof}
    For a single end $\Sigma$, since $A'(r)=\int_0^Lv\,dz=\int_0^L\sqrt{1+r^2|\nabla\Theta|^2}\,dz$, condition (ii) implies condition (i). There exist $C>0$ and $\bar{r}>r_0$ such that $A'(r)\leq Cr$ for $r>\bar{r}$. Therefore, $\int_{r_0}^\infty \frac{1}{A'(r)}\,dr\geq\int_{\bar{r}}^\infty \frac{1}{Cr}\,dr=\infty$, which implies the zero-capacity condition \eqref{zero_capacity_condition}.
    
    It takes some work to show that (iii) also implies the zero-capacity condition. From Theorem \ref{area_growth} with $\gamma=0$, we know that $|\Theta|=\mathcal{O}(1)$ implies $A(r)=\mathcal{O}(r^2)$. Now we show that $A(r)=\mathcal{O}(r^2)$ implies the zero-capacity condition \eqref{zero_capacity_condition}. By the Cauchy-Schwarz inequality,
    \begin{equation}\nonumber
    \left(\int_{r_0}^{\bar{r}}\frac{dr}{r}\right)^2\leq \left(\int_{r_0}^{\bar{r}}\frac{A'(r)}{r^2}\,dr\right)\left(\int_{r_0}^{\bar{r}}\frac{1}{A'(r)}\,dr\right).
    \end{equation}
    Now, using integration by parts, the assumption $A(r)=\mathcal{O}(r^2)$ gives
    \begin{equation}\nonumber
        \int_{r_0}^{\bar{r}}\frac{A'(r)}{r^2}\,dr=\left[\frac{A(r)}{r^2}\right]^{\bar{r}}_{r_0}+2\int_{r_0}^{\bar{r}}\frac{A(r)}{r^3}\,dr=\mathcal{O}(\log \bar{r}).
    \end{equation}
   Hence,
    \begin{equation}
        \int_{r_0}^{\bar{r}}\frac{dr}{\tilde{A}'(r)}\geq \frac{(\log \bar{r}-\log r_0)^2}{\int_{r_0}^{\bar{r}}\frac{A'(r)}{r^2}\,dr}=\Omega(\log \bar{r}).
    \end{equation}
This goes to infinity as $\bar{r}$ goes to infinity.
\end{proof}

\section{Geometry of a planar end}\label{sec:planar_end}
In this section, we focus on the properties of a single planar end rather than a complete translator with only planar ends. First, intrinsic differential equations are used to improve the gradient estimate. Then we can obtain a characterization of planar ends.

We use the following notation for intrinsic geometry: $\nabla_\Sigma$ and $\Delta_\Sigma$ denote the intrinsic gradient and the intrinsic Laplace-Beltrami operator on $\Sigma$, respectively. The natural differential operator on a translator is the drift Laplacian, $\mathcal{L}$, defined as
\begin{equation}
     \mathcal{L} = \Delta_\Sigma + \langle \hat{e}_z^\top, \nabla_\Sigma \cdot \rangle.
\end{equation}

\begin{lem}
Let $p_0 = (x_0, y_0, z_0)\in\Sigma$. Let $\bar{\rho}(x,y,z) = \sqrt{(x-x_0)^2 + (y-y_0)^2}$ be the radial distance to $x=x_0, y=y_0$. The following identities hold:
\begin{align}
     2 \leq \mathcal{L}(\bar{\rho}^2) &\leq 4, \label{eq:Lrho} \\
     |\mathcal{L}\Theta| &\leq r^{-2}. \label{eq:LTheta}
\end{align}
\end{lem}

\begin{proof}
Note that $\Delta_\Sigma x = \langle \Delta_\Sigma \mathbb{X}, \hat{e}_x \rangle = H\langle N,\hat{e}_x\rangle$. The drift term is 
\begin{equation}\nonumber
    \langle \hat{e}_z^\top, \nabla_\Sigma x \rangle =\langle \hat{e}_z - \langle \hat{e}_z, N \rangle N, \hat{e}_x-\langle N, \hat{e}_x\rangle N \rangle= - \langle \hat{e}_z, N \rangle \langle N, \hat{e}_x \rangle.
\end{equation}
Thus, from the soliton equation \eqref{eq:translator}, $\mathcal{L} x = (H - \langle N, \hat{e}_z \rangle)\langle N,\hat{e}_x\rangle = 0$.

From the drift chain rule $\mathcal{L}(f^2) = 2f \mathcal{L}f + 2|\nabla_\Sigma f|^2$, we get $\mathcal{L}((x-x_0)^2) = 2|\nabla_\Sigma x|^2 = 2|\hat{e}_x^\top|^2$. Similarly, we have $\mathcal{L}((y-y_0)^2) = 2|\nabla_\Sigma y|^2 = 2|\hat{e}_y^\top|^2$. Since $\Sigma$ is two-dimensional, $\sum_{j=1}^3 |\hat{e}_j^\top|^2 = 2$. Summing the two drift Laplacian equations yields $\mathcal{L}(\bar{\rho}^2) = 2(|\hat{e}_x^\top|^2 + |\hat{e}_y^\top|^2)=4-2|\hat{e}_z^\top|^2$. Since $0 \leq |\hat{e}_z^\top|^2 \le 1$, we conclude \eqref{eq:Lrho}: $2 \le \mathcal{L}(\bar{\rho}^2) \le 4$.

For \eqref{eq:LTheta}, since $\mathcal{L}x = 0$ and $\mathcal{L}y = 0$, by substituting $x=r\cos\Theta$, $y=r\sin\Theta$ and using the product rule $\mathcal{L}(fg) = g\mathcal{L}g + g\mathcal{L}f + 2\langle \nabla_\Sigma f, \nabla_\Sigma g \rangle$, we obtain 
\begin{align*}
     0 = \mathcal{L}(r \cos \Theta) &= \cos \Theta \mathcal{L}r + r(-\sin \Theta \mathcal{L}\Theta - \cos \Theta |\nabla_\Sigma \Theta|^2) - 2\sin \Theta \langle \nabla_\Sigma r, \nabla_\Sigma \Theta \rangle, \\
     0 = \mathcal{L}(r \sin \Theta) &= \sin \Theta \mathcal{L}r + r(\cos \Theta \mathcal{L}\Theta - \sin \Theta |\nabla_\Sigma \Theta|^2) + 2\cos \Theta \langle \nabla_\Sigma r, \nabla_\Sigma \Theta \rangle.
\end{align*}
Multiplying the first equation by $-\sin \Theta$, the second equation by $\cos \Theta$, and summing them together eliminates the $\mathcal{L}r$ and $|\nabla_\Sigma \Theta|^2$ terms, yielding the elegant relation
\begin{equation}
    r \mathcal{L}\Theta + 2\langle \nabla_\Sigma r, \nabla_\Sigma \Theta \rangle = 0.
\end{equation}
Substituting $\langle \nabla_\Sigma r, \nabla_\Sigma \Theta \rangle = \frac{\Theta_r}{v^2}$ into our relation gives
\begin{equation*}
     \mathcal{L}\Theta = -\frac{2\Theta_r}{r v^2}.
\end{equation*}
Finally, from $v^2 = 1 + r^2 \Theta_r^2 + r^2 \Theta_z^2$, we have $r|\Theta_r|\leq \frac{1}{2}(1+r^2\Theta_r^2)\leq \frac{1}{2}v^2$. This yields
\begin{equation}\nonumber
     |\mathcal{L}\Theta| = \frac{2}{r^2} \left( \frac{r|\Theta_r|}{v^2} \right) \le \frac{1}{r^2}.
\end{equation}
\end{proof}

We are going to follow the idea of Mu-Tao Wang \cite{MT} in proving an interior gradient estimate for minimal surface systems. First, we need to construct a test function. In $\mathbb{R}^3$, rotation around the $z$-axis is generated by the Killing vector field $-r \hat{e}_\theta$. Since such rotation commutes with translation in the $z$-direction, the normal component of $-r \hat{e}_\theta$ is a Jacobi field on the surface $\Sigma$. Therefore, $J = -r \langle \hat{e}_\theta, N \rangle = \frac{r}{v}$ satisfies the Jacobi equation
\begin{equation}
     (\mathcal{L} + |A|^2)J = 0.
\end{equation}

From the definition of a cylindrical end, $J$ is strictly positive. Define the test function $w = J^{-2} = r^{-2}+|\nabla \Theta|^2$.
\begin{lem}
The test function $w$ satisfies the following identity:
\begin{equation} \label{eq:Lw}
     \mathcal{L}w=2|A|^2w+\frac{3}{2}\frac{|\nabla_\Sigma w|^2}{w}. 
\end{equation}
\end{lem}
\begin{proof}
Applying the chain rule to $w = J^{-2}$ yields
\begin{equation}
\begin{split}
    \nabla_\Sigma w=-2 J^{-3}\nabla_\Sigma J, \quad \Delta_\Sigma w=-2J^{-3}\Delta_\Sigma J+6J^{-4}|\nabla_\Sigma J|^2.
\end{split}
\end{equation}
Substituting the geometric identity $\mathcal{L}J = -|A|^2 J$ and $|\nabla_\Sigma w|^2 = 4J^{-6}|\nabla_\Sigma J|^2$, we obtain
\begin{equation}
\begin{split}
\mathcal{L}w &= -2 J^{-3}\mathcal{L}J + 6J^{-4}|\nabla_\Sigma J|^2=2 w|A|^2 + \frac{3}{2}\frac{|\nabla_\Sigma w|^2}{w}.
\end{split}
\end{equation}
\end{proof}

Now, we can establish a gradient estimate on periodic translators.
\begin{thm}\label{thm:Grad_theta_decay_rate}
Let $\Sigma$ be a cylindrical end of a periodic translator. Let $\hat{p} \in \Sigma$ be a point at radial distance $\hat{r}$ with $\hat{r}>2 r_0$. If the oscillation of $\Theta$ satisfies 
\begin{equation}\nonumber
    \mathbf{osc}_{\{\frac{1}{2}\hat{r}<r<\frac{3}{2}\hat{r}\}}\Theta = \sup_{\{\frac{1}{2}\hat{r}<r<\frac{3}{2}\hat{r}\}} \Theta - \inf_{\{\frac{1}{2}\hat{r}<r<\frac{3}{2}\hat{r}\}}\Theta<\frac{1}{16},
\end{equation}
then the gradient at $\hat{p}$ satisfies
\begin{equation}\nonumber
      |\nabla \Theta(\hat{p})|^2 \leq \frac{7e^{10}}{e^5-1}\hat{r}^{-2}.
\end{equation}
\end{thm}

\begin{proof}
Let $b=\mathbf{osc}_{\{\frac{1}{2}\hat{r}<r<\frac{3}{2}\hat{r}\}}\Theta$. Let $\bar{\rho}$ be the radial distance to $\hat{p}$. We construct the spatial barrier $\phi$ and the exponential cut-off $\eta$ as follows:
\begin{equation}\nonumber
     \phi = \left(\Theta - \sup_{\{\frac{1}{2}\hat{r}<r<\frac{3}{2}\hat{r}\}}\Theta\right)+ 2b\left(1 - \frac{4\bar{\rho}^2}{\hat{r}^2}\right), \quad \quad \eta = e^{\mu \phi} - 1.
\end{equation}
We will choose an appropriate $\mu$ later. By construction, since $\phi\leq 0$ when $r=\frac{1}{2}\hat{r}$ or $\frac{3}{2}\hat{r}$, we also have $\eta \leq 0$ there. Consider the function $G = \eta w$. Since $\eta \leq 0$ on the boundary, $\Theta$ is periodic in $z$, and $G(\hat{p}) > 0$, $G$ must attain an interior maximum at some point $p$ with $r(p)\in(\frac{1}{2}\hat{r},\frac{3}{2}\hat{r})$.

At $p$, we have $\nabla_\Sigma w = -w \frac{\nabla_\Sigma \eta}{\eta}$ and $\mathcal{L}(\eta w) \leq 0$. 
Expanding the product rule and substituting \eqref{eq:Lw} yields
\begin{equation}\nonumber
     \mathcal{L}\eta +2\eta |A|^2-\frac{1}{2} \frac{|\nabla_\Sigma \eta|^2}{\eta} \leq 0.
\end{equation}
Dropping the positive $|A|^2$ term and substituting $\eta = e^{\mu \phi} - 1$, we obtain 
\begin{equation}\nonumber
     \quad \mathcal{L}\phi +\frac{\mu}{2} |\nabla_\Sigma \phi|^2 \leq 0.
\end{equation}
We bound the terms of $\phi$ using \eqref{eq:Lrho} and \eqref{eq:LTheta}:
\begin{equation}\nonumber
    \mathcal{L}\phi \geq -\frac{1}{r(p)^2} - 16\frac{b}{\hat{r}^2}, \quad |\nabla_\Sigma \phi|^2 \geq \frac{1}{2}|\nabla_\Sigma \Theta|^2 - 64\frac{b^2}{\hat{r}^2}.
\end{equation}
Substituting this into the inequality above yields
\begin{equation}\nonumber
    -\frac{1}{r(p)^2} - 16\frac{b}{\hat{r}^2} +\frac{\mu}{2} \left( \frac{1}{2}|\nabla_\Sigma \Theta(p)|^2 - 64\frac{b^2}{\hat{r}^2} \right) \leq 0.
\end{equation}
Solving for the squared gradient at the maximum point $p$ yields:
\begin{equation}\nonumber
\begin{split}
     |\nabla_\Sigma \Theta(p)|^2 &\leq \frac{4}{\mu}\left(\frac{1}{r(p)^2}+\frac{16b}{\hat{r}^2} \right)+ 128\frac{b^2}{\hat{r}^2}=\left(\mu^{-1}\left(16+64b\right)+128b^2\right) \hat{r}^{-2}.\\
\end{split}
\end{equation}
From the assumption, $b<\frac{1}{16}$. Now, choose $\mu=80$. This yields $|\nabla_\Sigma \Theta (p)|^2\leq \frac{3}{4}\hat{r}^{-2}$. From Equation \eqref{eq:ex_grad_to_in_grad}, we can deduce the coordinate gradient bound at $p$: $|\nabla\Theta(p)|^2\leq 3 \hat{r}^{-2}$.
 \begin{equation}\nonumber
    |\nabla\Theta(\hat{p})|^2<w(\hat{p})\leq \frac{\eta(p)}{\eta(\hat{p})}w(p)\leq \frac{7e^{10}}{e^{5}-1}\hat{r}^{-2}.
\end{equation}
\end{proof}

From the gradient estimate, we obtain the following characterization of a planar end.

\begin{thm}\label{thm:plannar_ends}
    If $\Sigma$ is a cylindrical end, then the following conditions are equivalent:
    \begin{enumerate}
        \item[(1)] $\Sigma$ is a planar end, i.e., $|\nabla\Theta|=\mathcal{O}(1)$.
        \item[(2)] There is a sequence $\{r_k\}_{k=1}^\infty$ with $\lim_{k\to\infty}r_k=\infty$ and $\lim_{k\to\infty}\mathbf{osc}_{z\in[0,L]}\Theta(r_k,z)=0$.
        \item[(3)] $\lim_{\bar{r}\to\infty}\mathbf{osc}_{\{r>\bar{r}\}}\Theta(r,z)=0$.
        \item[(4)] $|\nabla\Theta|=\mathcal{O}(r^{-1})$.
    \end{enumerate}
\end{thm}

\begin{proof}
We are going to show that all these conditions form a loop.

(1)$\implies$(2). From $|\nabla\Theta|=\mathcal{O}(1)$, there exist $C$ and $\bar{r}$ such that $|\nabla\Theta|<C$ when $r>\bar{r}$. By direct computation, for $r>\max\{C^{-1},\bar{r}\}$, $v=\sqrt{1+r^2|\nabla\Theta|^2}\leq 2Cr$. Therefore, $A'(r)=\int_0^Lv\, dz\leq 2CLr$. Using \eqref{eq:diff_ineq_new}, $0<F^2\leq F'A'$. Rearranging and integrating from $r_1$ to $r$ yields
\begin{equation}\nonumber
    \frac{1}{2CL}\log\left(\frac{r}{r_1}\right)=\int_{r_1}^r\frac{\,dr}{2CLr}\leq\int_{r_1}^r\frac{F'(s)}{F(s)^2}\,ds \le\frac{1}{F(r_1)}-\frac{1}{F(r)}.
\end{equation}
This gives a contradiction as $r$ goes to infinity if $\lim_{r\to\infty}F(r)\neq 0$. Therefore, we must have $F(r)<0$ for all $r$ and $\lim_{r\to\infty}F(r)=0^-$.

Since $\int_{r_0}^\infty F'(r)\, dr$ converges, there exists a sequence $\{r_k\}_{k=1}^\infty$ such that $\lim_{k\to\infty} F'(r_k)=0$. Using $v=\sqrt{1+r^2|\nabla \Theta|^2}\leq 2Cr$ for $r>\max\{C^{-1},\bar{r}\}$ again, we have 
\begin{equation}\nonumber
\begin{split}
    \lim_{k\to\infty}\int_0^L \Theta_z^2(r_k,z)\,dz&=\lim_{k\to\infty}2Cr_k^{-1}\int_0^L \frac{r_k^2\Theta_z^2}{2Cr_k}\,dz\leq \lim_{k\to\infty}2Cr_k^{-1}F'(r_k)=0.\\
\end{split}
\end{equation}
Therefore, the limit of the oscillation of $\Theta$ on this sequence is 
\begin{equation}\nonumber
\begin{split}
    \lim_{k\to\infty}\mathbf{osc}_{z\in [0,L]} \Theta(r_k,z)\leq\lim_{k\to\infty}\int_0^L |\Theta_z(r_k,z)|\,dz&\leq \lim_{k\to\infty}\left(\int_0^L\,dz\right)^{\frac{1}{2}}\left(\int_0^L\Theta_z^2\,dz\right)^{\frac{1}{2}}=0.
\end{split}
\end{equation}

(2)$\implies$(3). First of all, $|2m\pi|\leq \mathbf{osc}_{z\in[0,L]} \Theta(r_k,z)$. As $k$ goes to infinity, this implies $m=0$. We have the zero winding number condition. Define the functions 
\begin{equation}\nonumber
    \hat\Theta(r)=\max_{z\in[0,L]}\Theta(r,z), \quad \check{\Theta}(r)=\min_{z\in[0,L]}\Theta(r,z).
\end{equation}

Since the translator equation \eqref{eq:translator_theta_eqn} is locally uniformly elliptic on the cylindrical end, the strong maximum principle (see for example \cite{GT}) implies that a non-constant solution $\Theta$ cannot attain an interior maximum or minimum. Now, we consider a non-constant solution $\Theta$.

The maximum function $\hat{\Theta}$ cannot have any interior local maximum. Suppose not, and pick $\hat{r}$ to be a local maximum of $\hat{\Theta}$. Pick $\hat{z}$ such that $\hat{\Theta}(\hat{r})=\Theta(\hat{r},\hat{z})$. Then for any $r$ near $\hat{r}$, and any $z$, we must have
\begin{equation}\nonumber
    \Theta(r,z)\leq\hat{\Theta}(r)\leq\hat{\Theta}(\hat{r})=\Theta(\hat{r},\hat{z}).
\end{equation}
So $(\hat{r},\hat{z})$ would be an interior local maximum of $\Theta$, contradicting the strong maximum principle. The same argument applies to $\check{\Theta}$, and we can conclude that it cannot have any interior local minimum.  
Consequently, $\hat{\Theta}$ has at most one local minimum and $\check{\Theta}$ has at most one local maximum. Hence, both $\hat{\Theta}(r)$ and $\check{\Theta}(r)$ are eventually monotone. There is an $\bar{r}>0$ such that both $\hat{\Theta}$ and $\check{\Theta}$ are monotone on $[\bar{r},\infty)$. Since $\lim_{k\to\infty}\mathbf{osc}_z \Theta(r_k,z)=0$, we have
\begin{equation}\nonumber
    \lim_{r\to\infty}\mathbf{osc}_z \Theta(r,z)=\lim_{r\to\infty} \left(\hat{\Theta}(r)-\check{\Theta}(r)\right)=\lim_{k\to\infty} \left(\hat{\Theta}(r_k)-\check{\Theta}(r_k)\right)=\lim_{k\to\infty}\mathbf{osc}_z \Theta(r_k,z)=0.
\end{equation}
From this, we can exclude the case where $\hat{\Theta}$ is increasing and $\check{\Theta}$ is decreasing. Without loss of generality, assume $\hat{\Theta}(r)=\max_z\Theta(r,z)$ is decreasing. (If this is not the case, replace $\Theta$ by $-\Theta$.)

For any $\tilde{r}$, if $\phi(r)$ is a smooth upper test function of $\hat{\Theta}(r)$ at $\tilde{r}$, this means $\phi(\tilde{r})=\hat{\Theta}(\tilde{r})$ and for nearby $r$, $\phi(r)\geq\hat{\Theta}(r)$. From the definition of $\hat{\Theta}(r)$, there exists $\tilde{z}$ such that $\hat{\Theta}(\tilde{r})$ is attained at $\Theta(\tilde{r},\tilde{z})$. Therefore, $\phi(r)\geq\hat{\Theta}(r)\geq \Theta(r,\tilde{z})$ and $\phi(\tilde{r})=\hat{\Theta}(\tilde{r})= \Theta(\tilde{r},\tilde{z})$. Thus, $\phi'(\tilde{r})= \Theta_r(\tilde{r},\tilde{z})$ and $\phi''(\tilde{r})\geq\Theta_{rr}(\tilde{r},\tilde{z})$. At $(\tilde{r},\tilde{z})$, since $\hat{\Theta}$ is decreasing, for $r>\tilde{r}$, $\Theta(r,\tilde{z})\leq\hat{\Theta}(r)\leq \hat{\Theta}(\tilde{r})=\Theta(\tilde{r},\tilde{z})$, the derivative $\Theta_r(\tilde{r},\tilde{z})\leq 0$, and therefore $\phi'(\tilde{r})=\Theta_r(\tilde{r},\tilde{z})\leq 0$. We have the following inequality at $\tilde{r}$:
\begin{equation}\nonumber
    \phi''+\frac{2}{r}\phi'\geq\Theta_{rr} + \frac{2}{r} \Theta_r\geq \Theta_{rr} + (1 + r^2 \Theta_r^2) \Theta_{zz} +\frac{1}{r}(2+r^2\Theta_r^2) \Theta_r =0.
\end{equation}
Therefore, $\hat{\Theta}(r)$ is a viscosity subsolution of $\hat{\Theta}''+\frac{2}{r}\hat{\Theta}'\geq0$ (see for example \cite{CIL92}).

Setting $g(s)=\hat{\Theta}(s^{-1})$, we can deduce $g''\geq0$ in the viscosity sense. Therefore, $g$ is a continuous, viscosity convex function, which implies $g$ is convex. A lower bound for $\hat{\Theta}$ can be obtained by the support line $g(s)\geq g(\bar{s})-\bar{s}^{-2}\Theta_r(\bar{r},z(\bar{r}))(s-\bar{s})$. Therefore,
\begin{equation}
    \hat{\Theta}(r)\geq \hat{\Theta}(\bar{r})-\bar{r}^2\Theta_r(\bar{r},z(\bar{r}))\left(\frac{1}{r}-\frac{1}{\bar{r}}\right)\geq \hat{\Theta}(\bar{r})+\bar{r}\Theta_r(\bar{r},z(\bar{r})).
\end{equation}

Since $\hat{\Theta}(r)$ is decreasing and bounded below, $\lim_{r\to\infty}\hat{\Theta}(r)$ exists. Also, $\lim_{r\to\infty}\mathbf{osc}_z{\Theta}(r,z)=0$. Therefore, there exist a finite $\Theta^\infty$ such that $\lim_{r\to\infty}\Theta(r,z)=\Theta^\infty$ uniformly for any $z$. Therefore, $\lim_{\bar{r}\to\infty}\mathbf{osc}_{\{r>\bar{r}\}}\Theta(r,z)=0$. 

(3)$\implies$(4). Since $\lim_{\bar{r}\to\infty}\mathbf{osc}_{\{r>\bar{r}\}}\Theta(r,z)=0$, there exists $\bar{r}$ such that $\mathbf{osc}_{\{r>\bar{r}\}}\Theta(r,z)<\frac{1}{16}$. Condition (4) is then obtained from Theorem \ref{thm:Grad_theta_decay_rate}.

(4)$\implies$(1). Trivial.
\end{proof}

\begin{thm}\label{thm:properties_planar_end}
    If $\Sigma$ is a planar end, it has the following properties:
    \begin{enumerate}
        \item[(a)] The winding number is $m=0$.
        \item[(b)] $\lim_{r\to\infty}F(r)=0$.
        \item[(c)] $A'(r)=\mathcal{O}(1)$.
        \item[(d)] $A(r)=\mathcal{O}(r)$.
    \end{enumerate}
\end{thm}
\begin{proof}
    In the proof of the above theorem, we already showed that (1) implies (b). Condition (4) implies (c), and integrating it yields (d). From (d) and Theorem \ref{thm:cubic_lower_bound}, we can deduce (a).
\end{proof}

\begin{rmk}
    Note that $\hat{\Theta}=\max_z\Theta$ decreases with order $r^{-1}$. Therefore, the maximum $y$-coordinate, which is $\lim_{r\to\infty}r\sin\hat{\Theta}$, is bounded but it may not go to zero. An example is the plane $\Theta(r,z)=-\sin^{-1}(r^{-1})$. Note that the graph is not asymptotic to the plane $\Theta=0$. Instead, they are parallel and always maintain a constant distance of 1 from the $\Theta=0$ plane.
\end{rmk}

\section{Unbounded gradient: Helicoidal Ends}\label{sec:Halldorsson_Helicoid}
We have studied the case where $|\nabla\Theta|$ is bounded in previous sections: Corollary \ref{bounded_grad_rigidity} demonstrates that the only complete periodic translator with cylindrical ends of bounded gradient is the vertical plane, whereas Theorem \ref{thm:properties_planar_end} states that a bounded gradient on a cylindrical end implies a zero winding number.

In this section, we turn our attention to the regime where $|\nabla\Theta|$ is unbounded. As mentioned in the introduction, one of the known examples is the helicoidal surface given by Halldorsson in \cite{H}. First, we compute some geometric quantities of Halldorsson's surface for large $r$.

Let $\omega=\frac{2m\pi}{L}$ be the rotational speed. Putting $\Theta^\omega(r,z)=\phi(r)+\omega z$ into Equation \eqref{eq:translator_theta_eqn} yields
\begin{equation}\label{eqn:helicoid_translator}
    \left(1 + \omega^2r^2\right)\phi'' + \frac{1}{r}\left(2+r^2\left((\phi')^2+\omega^2\right)\right) \phi' 
    =  -\left(1+r^2\left((\phi')^2+\omega^2\right)\right)\omega.
\end{equation}

To study the behavior for large $r$, we use a change of variable $s = r^{-2}$ and assume an ansatz of the form $\phi'(r)\equiv rG(r^{-2}) = s^{-\frac{1}{2}}G(s)$, where the profile function $G(s)$ is smooth up to the boundary $s=0$. Under this change of variable, $\phi''(r) = G(s) - 2s G'(s)$. Substituting these identities into \eqref{eqn:helicoid_translator}, we obtain the following first-order equation for $G(s)$:
\begin{equation}\label{eqn:Gs}
    s(s + \omega^2)(G - 2sG') + (2s^2 + G^2 + s\omega^2)G + (s^2 + G^2 + s\omega^2)\omega = 0.
\end{equation}

We assume the surface flares out at spatial infinity, meaning $\lim_{r\to\infty}|\phi'(r)|=\infty$, which equivalently forces $\lim_{s\to 0^+}\frac{|G(s)|}{\sqrt{s}}=\infty$. Because $G$ is smooth up to the boundary $s=0$, it admits a Taylor expansion, i.e., $G(s) = G_0 + G_1 s + G_2 s^2 + \mathcal{O}(s^3)$ for $s>0$. Plugging this expansion into \eqref{eqn:Gs} gives:
\begin{equation}
\begin{split}
    &(G_0^3 + \omega G_0^2) + (2\omega^2 G_0 + 3G_0^2 G_1 + 2\omega G_0 G_1 + \omega^3)s \\
    &+ \left(3G_0 + 3G_0 G_1^2 + \omega G_1^2 + \omega + (3G_0^2 + 2\omega G_0)b_2\right)s^2 + \mathcal{O}(s^3) = 0.
\end{split}
\end{equation}
The assumption $\lim_{s\to 0^+}\frac{|G(s)|}{\sqrt{s}}=\infty$ implies $b_0\neq 0$, which allows us to solve for the coefficients:
\begin{equation}\nonumber
    G(s) = -\omega + \omega s + \left(2\omega+\frac{2}{\omega}\right)s^2+\mathcal{O}(s^3).
\end{equation}
Transforming back to the variable $r$ yields
\begin{equation}
\begin{split}
    \phi'(r) &= -\omega r + \omega r^{-1} + \left(2\omega + \frac{2}{\omega}\right)r^{-3} + \mathcal{O}(r^{-5}), \\
    \phi''(r) &= -\omega - \omega r^{-2} - \left(6\omega + \frac{6}{\omega}\right)r^{-4} + \mathcal{O}(r^{-6}).
\end{split}    
\end{equation}
Integrating $\phi'(r)$ yields the profile curve:
\begin{equation}
    \phi(r)=-\frac{\omega}{2}r^2+\omega \log r-\frac{2}{3}\left(\omega+\frac{1}{\omega}\right)r^{-2}+C+\mathcal{O}(r^{-4})
\end{equation}
for some constant $C$.

Evaluating $H$ and $K$ with these controlled profiles yields the exact expansions:
\begin{equation}\label{eq:curvature_decay}
    H = r^{-1} + \frac{1}{2}r^{-3} + \mathcal{O}(r^{-5}), \quad K = r^{-4} +2 r^{-6} + \mathcal{O}(r^{-8}).
\end{equation}
Thus, for large $r$, $H,K>0$, and the cylindrical end of Halldorsson's helicoidal translator is actually strictly convex. The norm of the second fundamental form is
\begin{equation}
    |A|^2 = H^2 - 2K = r^{-2} - r^{-4} + \mathcal{O}(r^{-6}).
\end{equation}
\begin{rmk}
In \cite{H}, the author studies helicoidal surfaces with pitch $h>0$ which rotate with unit speed under mean curvature flow. They can be regarded as translating solutions with speed $(0,0,-h)$. If we scale up the surfaces by a factor of $h$, the new surfaces are translating solutions with speed $(0,0,-1)$ and helicoidal pitch $h^2$. Reflecting with respect to the $x$-axis yields surfaces with pitch $h^2$ and translating speed $(0,0,1)$. This is the surface we are studying. Moreover, in this work, it is possible to let the pitch $h$ go to infinity to obtain a solution moving by rotation in curve shortening flow, such as the famous Yin-Yang curve. However, this curve does not appear in our framework. 
\end{rmk}

We now define a new class of cylindrical ends that exhibit a specific gradient divergence rate similar to Halldorsson's helicoidal surface.
\begin{defn}\label{helicoidal_end_defn}
For a cylindrical end $\Sigma$ with period $L$, define the \textbf{average angular speed} $\omega=\frac{2m\pi}{L}$. $\Sigma$ is said to be a \textbf{helicoidal end} if it has a positive winding number $m\in\mathbb{N}$, and satisfies the following asymptotic behavior:
\begin{equation*}
       \lim_{r\to\infty}\frac{1}{r}\Theta_r(r,z)=-\omega\quad\text{and}\quad\lim_{r\to\infty}\Theta_z(r,z)=\omega.
    \end{equation*}
\end{defn}

We can deduce several geometric properties of helicoidal ends.

\begin{thm}\label{thm:helicoidal_geometry}
    Let $\Sigma$ be a helicoidal end. Then for sufficiently large $r$, $\Sigma$ is strictly mean convex and exhibits the following asymptotic behaviors:
    \begin{enumerate}
        \item Exact Cubic Area Growth: $\lim_{r\to\infty} \frac{A(r)}{r^3} = \frac{2m\pi}{3}$.
        \item Mean Curvature Decay: For all $z$, $\lim_{r\to\infty} rH(r,z) = 1$.
        \item Asymptotic Normal: For all $z$, $\lim_{r\to\infty} N(r,z) = -\hat{e}_r$.
        \item Energy Quantization via Boundary Flux: $\lim_{r\to\infty} \frac{F(r)}{r} =\lim_{r\to\infty} F'(r)= 2m\pi$.
    \end{enumerate}
\end{thm}
\begin{proof}
    By Definition \ref{helicoidal_end_defn}, the limits of derivatives imply that the ratio between the area element and $r^2$ converges strictly to the average angular speed:
    \begin{equation}\nonumber
        \lim_{r\to\infty} \frac{v}{r^2} = \lim_{r\to\infty} \sqrt{\frac{1}{r^4} + \left(\frac{\Theta_r}{r}\right)^2 + \left(\frac{\Theta_z}{r}\right)^2} = \sqrt{0 + \left(-\omega\right)^2 + 0} = \omega.
    \end{equation}
    
    (1): The derivative of the area is given by $A'(r) = \int_0^L v \, dz$. Using the uniform limit above and substituting $\omega = \frac{2m\pi}{L}$, we obtain:
    \begin{equation}\nonumber
        \lim_{r\to\infty} \frac{A'(r)}{r^2} = \int_0^L \omega \, dz = \omega L = 2m\pi.
    \end{equation}
    The area growth rate can be obtained by Applying L'Hôpital's rule  
    \begin{equation}\nonumber
        \lim_{r\to\infty} \frac{A(r)}{r^3} = \lim_{r\to\infty}\frac{A'(r)}{3r^2} = \frac{2m\pi}{3}.
    \end{equation}

    (2): The mean curvature is given by $H = \frac{r\Theta_z}{v}$. Therefore,
    \begin{equation}\nonumber
        \lim_{r\to\infty} rH = \lim_{r\to\infty} \frac{\Theta_z}{\frac{v}{r^2}} = \frac{\omega}{\omega} = 1.
    \end{equation}
    Since $rH$ goes to $1$ as $r$ goes to infinity, for sufficiently large $r$, we have strict mean convexity.

    (3): The unit normal is computed in Equation \eqref{gauss map}. 
    \begin{equation}\nonumber
        \lim_{r\to\infty} N = \lim_{r\to\infty} \frac{\left(\frac{\Theta_r}{r}\right)\hat{e}_r - \frac{1}{r^2}\hat{e}_\theta + \left(\frac{\Theta_z}{r}\right)\hat{e}_z}{\frac{v}{r^2}} = \frac{-\omega\hat{e}_r - 0 + 0}{\omega} = -\hat{e}_r.
    \end{equation}

    (4): Factoring $r^2$ from the area element $v$, the limit of the flux integral is given by:
    \begin{equation}\nonumber
    \begin{split}
        \lim_{r\to\infty} F'(r) &= \lim_{r \to \infty} \int_0^L \frac{ r^2\Theta_z^2}{v} \, dz=\lim_{r \to \infty} \int_0^L \frac{ \Theta_z^2}{\sqrt{\frac{1}{r^4}+\left(\frac{\Theta_r}{r}\right)^2+\left(\frac{\Theta_z}{r}\right)^2}} \, dz \\
        &= \int_0^L \frac{\omega^2}{\omega} \, dz  = \int_0^L \omega \, dz = 2m\pi.
    \end{split}
    \end{equation}
    and $\lim_{r\to\infty} \frac{F(r)}{r} =\lim_{r\to\infty} F'(r)$ follows from L'Hôpital's rule.
\end{proof}

\section{Classification of cylindrical ends under the assumption of a bounded Hessian condition}\label{sec:classification} 

The existence of helicoidal ends (see Definition \ref{helicoidal_end_defn}) from Halldorsson's example leads to a natural classification question about the types of ends a periodic translator can have.

For translating solitons, the asymptotic geometry of the ends is governed by a quasilinear elliptic equation of mean curvature type. When $|\nabla \Theta|$ becomes unbounded, the operator loses uniform ellipticity, which may give rise to pathological spatial oscillations. We resolve Question~\ref{classification_of_end}—namely, the classification of cylindrical ends—under a uniform Hessian bound. Before stating our main theorem, we establish several key properties of $\Theta$ under this Hessian control:

\begin{lem}\label{lem:gradient_bound_under_hessian_bound}
    Let $\Sigma$ be a cylindrical end of a properly immersed periodic translating soliton with period $L>0$. Assume $\Theta(r,z)$ is $C^2$ with a uniform Hessian bound $|\nabla^2\Theta| \leq C$ for all $(r,z)\in[r_0,\infty)\times[0,L]$.
    Let $\omega=\frac{2m\pi}{L}$ be the average rotational speed. Then, for all $(r,z)\in[r_0,\infty)\times[0,L]$ and any $z_1,z_2\in[0,L]$, the following estimates hold:
    \begin{equation}
    \begin{split}
        \left|\Theta_z-\omega\right|&\leq CL,\\
        \left|\Theta_r(r,z_1)-\Theta_r(r,z_2)\right|&\le CL,\\
        |\Theta_r(r,z)-\Theta_r(r_0,z)|&\leq C|r-r_0|.\\
    \end{split}
    \end{equation}
    Therefore, $|\Theta_z|=\mathcal{O}(1)$, $|\Theta_r|=\mathcal{O}(r)$, and $\textbf{osc}_z\Theta_r=\mathcal{O}(1)$.
\end{lem}
\begin{proof}
    By the Mean Value Theorem, since $\Theta(r,L)-\Theta(r,0)=2m\pi$, for every fixed $r$, there exists $z^*(r) \in [0,L]$ such that $\Theta_z(r, z^*(r)) =\frac{2m\pi}{L}=\omega$. Applying the fundamental theorem of calculus from $z^*(r)$ to an arbitrary $z \in [0,L]$ yields
\begin{equation}
    |\Theta_z(r,z)- \Theta_z(r, z^*(r))| \le \left| \int_{z^*(r)}^z \Theta_{zz}(r,s) \,ds \right| \le C|z - z^*(r)| \leq CL.
\end{equation}
In particular, when $m=0$, the vertical gradient $\Theta_z$ is bounded by $CL$. 

Similarly, we can use the fundamental theorem of calculus to show that 
\begin{equation}
    |\Theta_r(r,z_1)- \Theta_r(r, z_2)| \le \left| \int_{z_2}^{z_1} \Theta_{rz}(r,s) \,ds \right| \le CL,
\end{equation}
and
\begin{equation}
    |\Theta_r(r,z)- \Theta_r(r_0, z)| \le \left| \int_{r_0}^r \Theta_{rr}(t,z) \,dt \right| \le C|r - r_0|.
\end{equation}
\end{proof}

\begin{lem}\label{lem:topological_obstruction_zero_winding}
Let $\Sigma$ satisfy the same hypotheses as in Lemma \ref{lem:gradient_bound_under_hessian_bound}, and also suppose it has an unbounded gradient $|\nabla\Theta|$. Then its winding number is positive, which means $m \geq 1$. 
\end{lem}

\begin{proof}
By Lemma \ref{lem:gradient_bound_under_hessian_bound}, we have $|\Theta_r|=\mathcal{O}(r)$ and $|\Theta_z|=\mathcal{O}(1)$. Hence, $|\nabla\Theta|=\mathcal{O}(r)$ and $v=\sqrt{1+r^2|\nabla\Theta|^2}=\mathcal{O}(r^2)$.

Assume the contrary, that $m=0$. We first claim that $F'(r)=\Omega(1)$. Suppose not; since $F'(r)\ge 0$, there exists a sequence $\{r_k\}_{k=1}^\infty$ tending to $\infty$ such that $\lim_{k\to\infty}F'(r_k)=0$. Therefore,
\begin{equation}\nonumber
    \left(\mathbf{osc}_{z\in[0,L]}\Theta(r,z)\right)^2 \leq \left(\int_0^L|\Theta_z|\,dz\right)^2 \leq \left(\int_0^L\,dz\right)\int_0^L\Theta_z^2\,dz\le C\int_0^L \frac{r^2\Theta_z^2}{v}\,dz=CF'(r).
\end{equation}
Hence, $\lim_{k\to\infty}\mathbf{osc}_{z\in[0,L]}\Theta(r_k,z)=0$. However, Theorem \ref{thm:plannar_ends} tells us that $|\nabla\Theta|=\mathcal{O}(r^{-1})$, contradicting the assumption that $|\nabla\Theta|$ is unbounded. We conclude that $F'(r)=\Omega(1)$, and integrating it yields $F(r)=\Omega(r)$.

On the other hand, since $\int_0^L\Theta_z\, dz=0$ and $|\Theta_z|<CL$, using \eqref{eq:flux}, we can estimate:
\begin{equation}\label{eqn:frr}
    \frac{F(r)}{r}=-\int_0^L\frac{r\Theta_r\Theta_z}{v}\,dz=-\int_0^L\left(\frac{r\Theta_r}{v}-\frac{r\Theta_r}{v}(r,0)\right)\Theta_z\,dz\leq CL^2 \mathbf{osc}_z\left(\frac{r\Theta_r}{v}\right).
\end{equation}
For any $r$, let $K(r)=\max_{z\in[0,L]}\Theta_r(r,z)$. We have, for any $z$,
\begin{equation}
\begin{split}
    \frac{r\Theta_r}{v}&=\frac{\Theta_r}{\sqrt{r^{-2}+\Theta_r^2+\Theta_z^2}}\leq 1,\\
    \frac{r\Theta_r}{v}&=\frac{\Theta_r}{\sqrt{r^{-2}+\Theta_r^2+\Theta_z^2}}\geq \frac{K(r)-CL}{\sqrt{r^{-2}+K(r)^2+C^2L^2}}.
\end{split}
\end{equation}

Due to $|\Theta_r|=\mathcal{O}(r)$, $|\Theta_z|=\mathcal{O}(1)$, and the unbounded gradient, we can find a blow-up sequence $\{r_k\}$ such that $\lim_{k\to\infty} r_k=\infty$ and $\lim_{k\to\infty}K(r_k)=\infty$. We obtain
\begin{equation}\nonumber
    \lim_{k\to\infty}\mathbf{osc}_z\left(\frac{r\Theta_r}{v}\right)\leq \lim_{k\to\infty}\left(1-\frac{K(r_k)-CL}{\sqrt{r_k^{-2}+K(r_k)^2+C^2L^2}}\right)=0.
\end{equation}
Plugging this sequence into \eqref{eqn:frr}, we find that $\lim_{k\to\infty}\frac{F(r_k)}{r_k}= 0$, which contradicts $F(r)=\Omega(r)$. Therefore, the assumption $m=0$ is false, and hence $m\ge 1$.
\end{proof}

\begin{lem}\label{lem:blow_up_sequence_pde}
Let $\Sigma$ satisfy the same hypotheses as in Lemma \ref{lem:gradient_bound_under_hessian_bound} and denote $\omega=\frac{2m\pi}{L}$. Suppose that there exists a sequence $\{r_k\}_{k=1}^{\infty}$ with $r_k$ tending to infinity such that
\begin{equation}
    \lim_{k\to\infty} \min_{z\in[0,L]} |\Theta_r(r_k,z)|=\infty.
\end{equation}
Then, as $k$ goes to infinity,
\begin{equation}\label{eq:uniform_theta_r}
    \lim_{k\to\infty}\frac{-\Theta_r(r_k,z)}{r_k}
    =\omega,
\end{equation}
and 
\begin{equation}\label{eq:uniform_theta_z}
    \lim_{k\to\infty} \Theta_z(r_k,z)=\omega.
\end{equation}
These limits are uniform in $z$.
\end{lem}

\begin{proof} Dividing the translator equation \eqref{eq:translator_theta_eqn} by $v^2$,
we obtain
\begin{equation}\label{pde_R}
    \Theta_{zz}+\Theta_z=-\frac{1}{r}\Theta_r+\mathcal R(r,z),
\end{equation}
where
\begin{equation}
    \mathcal R(r,z) = \frac{2r^2\Theta_r\Theta_z}{v^2}\Theta_{rz} + \frac{r^2\Theta_z^2}{v^2}\Theta_{zz} - \frac{1+r^2\Theta_z^2}{v^2}\Theta_{rr} - \frac{1}{rv^2}\Theta_r.
\end{equation}
By the gradient bound from Lemma \ref{lem:gradient_bound_under_hessian_bound}, along the sequence $\{r_k\}$, we have the uniform convergence
\begin{equation}\nonumber
    \lim_{k\to\infty}|\mathcal R(r_k,z)|= 0.
\end{equation}

First, we establish the convergence of $-\frac{\Theta_r(r_k,z)}{r_k}$. Using the periodicity of $\Theta_z$ and the definition of the winding number, we obtain
\begin{equation}\nonumber
    \int_0^L \Theta_{zz}(r_k,z)\,dz=0, \quad \int_0^L \Theta_z(r_k,z)\,dz=2m\pi.
\end{equation}
Hence, integrating \eqref{pde_R} over one period $[0,L]$ yields
\begin{equation}
    2m\pi=\int_0^L -\frac{1}{r_k}\Theta_r(r_k,z)\,dz+\int_0^L \mathcal{R}(r_k,z)\,dz.
\end{equation}
Since $\lim_{k\to\infty}|\mathcal R(r_k,z)|= 0$ uniformly, it follows that
\begin{equation}\label{eq:average_theta_r}
    \lim_{k\to\infty}\frac{1}{L}\int_0^L -\frac{1}{r_k}\Theta_r(r_k,z)\,dz = \frac{2m\pi}{L} =
    \omega.
\end{equation}

By Lemma \ref{lem:gradient_bound_under_hessian_bound}, for every $z\in[0,L]$,
\begin{equation}\nonumber
    \left|\frac{1}{L}\int_0^L \frac{1}{r_k}\Theta_r(r_k,s)\,ds -\frac{1}{r_k}\Theta_r(r_k,z)\right| \leq \frac{1}{Lr_k}\int_0^L |\Theta_r(r_k,s)-\Theta_r(r_k,z)|\,ds \leq \frac{C}{r_k}.
\end{equation}
Consequently, we obtain the uniform limit:
\begin{equation}\nonumber
    \lim_{k\to\infty} \left|\frac{1}{L}\int_0^L \frac{1}{r_k}\Theta_r(r_k,s)\,ds -\frac{1}{r_k}\Theta_r(r_k,z) \right|=0.
\end{equation}
Combining this with \eqref{eq:average_theta_r}, we conclude that
\begin{equation}\nonumber
    \lim_{k\to\infty}\frac{-\Theta_r(r_k,z)}{r_k}=\omega,
\end{equation}
and this convergence is uniform in $z$.

Now, we can establish the convergence of $\Theta_z$. Using the periodicity $\Theta_z(r_k,z+L)=\Theta_z(r_k,z)$, the periodic solution to
\eqref{pde_R} is given by
\begin{equation}\label{eq:theta_z_representation}
    \Theta_z(r_k,z) = \int_z^{z+L}
    \frac{e^{s-z}}{e^L-1}\left(-\frac{1}{r_k}\Theta_r(r_k,s)+\mathcal R(r_k,s)\right)\,ds.
\end{equation}
Since
\begin{equation}
    \int_z^{z+L}\frac{e^{s-z}}{e^L-1}\,ds=1,
\end{equation}
we obtain
\begin{equation}\nonumber
    |\Theta_z(r_k,z)-\omega|=
    \left|
    \int_z^{z+L}
    \frac{e^{s-z}}{e^L-1}
    \left(-\frac{1}{r_k}\Theta_r(r_k,s)+\mathcal R(r_k,s)-\omega\right)\,ds
    \right|.
\end{equation}
Since $\left(-\frac{1}{r_k}\Theta_r(r_k,z)+\mathcal R(r_k,z)\right)$ converges uniformly to $\omega$ as $k$ goes to infinity, we deduce that
\begin{equation}\nonumber
    \lim_{k\to\infty} |\Theta_z(r_k,z)-\omega|=0,
\end{equation}
and this convergence is uniform in $z$. This completes the proof.
\end{proof}

\begin{rmk}\label{rmk:continuous_limit}
While Lemma \ref{lem:blow_up_sequence_pde} is stated for a discrete sequence $\{r_k\}$ to facilitate contradiction arguments, its proof relies entirely on the vanishing of the error term $\mathcal{R}(r,z)$ as $|\Theta_r|$ tends to infinity. Consequently, if the radial derivative blows up globally---that is, if 
$$\lim_{r \to \infty} \min_{z\in[0,L]} |\Theta_r(r,z)| = \infty$$ 
continuously---then the discrete limits in \eqref{eq:uniform_theta_r} and \eqref{eq:uniform_theta_z} hold as continuous limits as $r$ tends to infinity.
\end{rmk}

With all the previous lemmata, we can now classify the cylindrical ends of a periodic translator. We prove that under the Hessian bound condition, the analytic dichotomy of a bounded versus unbounded gradient completely exhausts all geometric possibilities, forcing a cylindrical end to be either asymptotically planar or asymptotically helicoidal. We state our main theorem for this section as follows:

\begin{thm}\label{thm:classification_end_bounded_hessian}
Let $\Sigma$ be a cylindrical end of a properly immersed periodic translating soliton with period $L>0$. Assume $\Theta(r,z)$ is $C^2$ with a uniform Hessian bound $|\nabla^2\Theta| \leq C$ for all $(r,z)\in[r_0,\infty)\times[0,L]$. Then $\Sigma$ must be either a planar end or a helicoidal end. Furthermore, the first case occurs if and only if $|\nabla\Theta|$ is bounded, and the second case occurs if and only if $|\nabla\Theta|$ is unbounded.
\end{thm}

\begin{proof} 
First, if $|\nabla\Theta|$ is bounded, then by definition $\Sigma$ is a planar end. 
Next, we deal with the case where $|\nabla\Theta|$ is unbounded. Since $|\Theta_z|=\mathcal{O}(1)$ for any winding number $m$ by Lemma \ref{lem:gradient_bound_under_hessian_bound}, the unboundedness of $|\nabla\Theta|$ is equivalent to the unboundedness of $|\Theta_r|$. 
By Lemma \ref{lem:topological_obstruction_zero_winding}, this unbounded gradient implies that the winding number is $m \geq 1$.

Let $v(r) = \min_{z \in [0,L]} -\Theta_r(r, z)$. From Lemma \ref{lem:gradient_bound_under_hessian_bound}, we have $\textbf{osc}_z\Theta_r(r,z)<CL$ for all $r>r_0$. This implies that $v(r)\leq -\Theta_r\leq v(r)+CL$. Because $|\Theta_r|$ is unbounded, the minimum function $v(r)$ must also be unbounded. There exists a sequence $\{r_k\}_{k=1}^\infty$ tending to infinity such that $\lim_{k\to\infty}|v(r_k)|=\infty$. Suppose there are infinitely many indices $k_j$ such that $v(r_{k_j})<0$. Then, by Lemma \ref{lem:blow_up_sequence_pde},
\begin{equation}\nonumber
    \omega=\lim_{j\to\infty} \frac{-\Theta_r(r_{k_j},z)-CL}{r_{k_j}}\leq \lim_{j\to\infty} \frac{v(r_{k_j})}{r_{k_j}}\leq 0.
\end{equation}
This is a contradiction. Therefore, $v(r_k)>0$ for sufficiently large $k$. By passing to a subsequence, we may assume $v(r_k)>0$, $r_k>k^2$ and $\lim_{k\to\infty}v(r_k)=\infty$.

We claim that $-\Theta_r=\Omega(r)$. Suppose not; then there exists a sequence $\{\tilde{r}_k\}_{k=1}^\infty$ tending to infinity such that $v(\tilde{r}_k)<\frac{\tilde{r}_k}{k}$. Again, we can pass to a subsequence such that $\tilde{r}_k>k^2$.

Now, if $v(r_k)<\frac{r_k}{k}$, we set $q_k=r_k$. In this case, we have $v(q_k)<\frac{q_k}{k}$ and $\lim_{k\to\infty}v(q_k)=\infty$. If $v(r_k)\geq\frac{r_k}{k}$, since $v(\tilde{r}_k)<\frac{\tilde{r}_k}{k}$, the intermediate value theorem implies that there exists $q_k$ between $r_k$ and $\tilde{r}_k$ satisfying $v(q_k)=\frac{q_k}{k}$. Since $q_k>k^2$, it follows that $v(q_k)>k$ and $\lim_{k\to\infty}v(q_k)>\lim_{k\to\infty}k=\infty$. In either case, the newly constructed sequence $\{q_k\}$ satisfies $v(q_k)\leq\frac{q_k}{k}$ and $\lim_{k\to\infty}v(q_k)=\infty$. Again, from Lemma \ref{lem:blow_up_sequence_pde},
\begin{equation}\nonumber
    \omega=\lim_{k\to\infty}\frac{-\Theta_r(q_k,z)-CL}{q_k}\leq \lim_{k\to\infty}\frac{v(q_k)}{q_k}\leq \lim_{k\to\infty}\frac{1}{k}=0.
\end{equation}
This is a contradiction. Therefore, we have shown our claim $-\Theta_r = \Omega(r)$.

The bound $-\Theta_r = \Omega(r)$ guarantees that $\lim_{r\to\infty}\min_{z \in [0,L]} |\Theta_r(r, z)| \geq \lim_{r\to\infty}C_2 r= \infty$. Because the radial derivative blows up globally, we can apply Remark \ref{rmk:continuous_limit}. The results of Lemma \ref{lem:blow_up_sequence_pde} yield the continuous uniform limits:
\[ \lim_{r\to\infty} \frac{1}{r}\Theta_r(r, z) = -\omega, \quad \text{and} \quad \lim_{r\to\infty} \Theta_z(r, z) = \omega \]

These uniform limits, together with $m\geq 1$, satisfy the geometric conditions established for a helicoidal end (see Definition \ref{helicoidal_end_defn}). 
Thus, $\Sigma$ is a planar end if and only if $|\nabla \Theta|$ is bounded, and it is a helicoidal end if and only if $|\nabla \Theta|$ is unbounded. This completes the proof.
\end{proof}

\end{document}